\documentclass[journal]{IEEEtran}

\usepackage{amsthm}
\usepackage{pifont}
\usepackage{todonotes,graphicx}
\usepackage{latexsym,amssymb,amsmath, amsbsy,amsopn, amstext}
\usepackage{graphicx,epsfig,tikz,pgf,hyperref,cancel,color,float,ifpdf}
\usepackage{extarrows,mathrsfs,cite}
\usepackage{amsmath,  amssymb,stfloats}
\usepackage{booktabs, multirow}
\usepackage{subcaption}
\usepackage{tikz}
\usetikzlibrary{arrows.meta,calc,decorations.pathreplacing}
\usetikzlibrary{automata, positioning, arrows}

\usepackage[ruled,vlined,linesnumbered]{algorithm2e}
\usepackage{bm}
\usepackage{bbm}

\usepackage{etoolbox}
\makeatletter
\patchcmd{\@makecaption}
  {\scshape}
  {}
  {}
  {}
\makeatother
\usepackage{makecell}
\usepackage{graphicx}
\usepackage{arydshln}
\makeatletter
\patchcmd{\@algocf@start}
  {-1.5em}
  {0pt}
  {}{}
\makeatother

\renewcommand{\arraystretch}{0.8}

\graphicspath{{./fig/}}

\newtheorem{definition}{\bfseries Definition}
\newtheorem{proposition}{\bfseries Proposition}
\newtheorem{example}{\bfseries Example}
\newtheorem{assumption}{\it Assumption}
\newtheorem{theorem}{\bfseries Theorem}
\newtheorem{corollary}{\bfseries Corollary}
\newtheorem{lemma}{\bfseries Lemma}

\newtheorem{remark}{\bfseries Remark}

\newtheorem{problem}{\bfseries Problem}

\def\u{\bm{u}}

\newcommand{\mm}[1]{\mathcal{#1}}
\newcommand{\mt}[1]{\boldsymbol{#1}}
\newcommand{\cmark}{\ding{51}}%
\newcommand{\xmark}{\ding{55}}%

\newcommand{\A}{\boldsymbol{A}}

\SetKw{KwParFor}{\textbf{parfor}}

\newcommand{\R}{\mathbb{R}}

\newcommand{\Zc}{\mathcal{Z}}

\newcommand{\mat}[1]{\begin{bmatrix} #1 \end{bmatrix}}
\newcommand{\hz}[1]{\langle G^c_{#1},\allowbreak G^b_{#1},\allowbreak c_{#1},\allowbreak A^c_{#1},\allowbreak A^b_{#1},\allowbreak b_{#1} \rangle}

\newcommand{\czz}[2]{\langle #2{G}_{#1},\allowbreak #2{c}_{#1},\allowbreak #2{A}_{#1},\allowbreak #2{b}_{#1} \rangle}

\newcommand{\Cset}{\mathcal{C}}

\newcommand{\Rset}{\mathcal{R}}
\newcommand{\Hset}{\mathcal{H}}
\newcommand{\Zset}{\mathcal{Z}}

\newcommand{\conv}{\operatorname{conv}}

\allowdisplaybreaks[4]

\usepackage{xcolor}
\newif\ifdraft

\drafttrue

\title{\LARGE \bf Verifying Invariance of ReLU Neural Network Control Systems via Constrained Zonotopes}
\author{Hang Zhang and Xiangru Xu
\thanks{Hang Zhang and Xiangru Xu are with the Department of Mechanical Engineering, University of Wisconsin-Madison, Madison, WI, USA. Email: 
{\tt\small \{hang.zhang,xiangru.xu\}@wisc.edu}.}}

\begin{document}

\maketitle

\begin{abstract}
Forward invariance ensures that trajectories starting in a prescribed set remain in that set for all future time. Verifying this property for neural network control systems (NNCSs) is challenging due to the nonlinear closed-loop dynamics induced by neural network controllers. This paper develops an optimization-based approach for verifying forward invariance of constrained zonotopes (CZs) for discrete-time linear plants controlled by ReLU feedforward neural networks. Using an exact hybrid zonotope (HZ) representation of the one-step forward reachable set, forward invariance is equivalent to containment of its convex hull in the prescribed CZ. We derive an exact mixed-integer linear programming (MILP) formulation for CZ containment and sufficient linear programming (LP) conditions based on MILP relaxations and global affine mappings between CZ factor spaces. These conditions operate directly on CZ representations without conversion to other set representations. We also establish conditions under which the affine-mapping LP test is necessary and sufficient. Furthermore, we develop a lift-and-project construction of a nested hierarchy of CZ overapproximations of the convex hull of an HZ, which becomes exact at the final level. Combining these results yields a sound, complete, and finitely terminating algorithm for forward invariance verification. Numerical examples evaluate the conservatism and computational costs of the proposed containment conditions, illustrate the progressive tightening of the convex-hull approximations, and demonstrate forward invariance verification for an NNCS.

\end{abstract}

\section{Introduction} \label{sec:intro}
With the widespread adoption of neural networks (NNs), an increasing number of dynamical systems incorporate NN components to learn residual dynamics or feedback controllers from data \cite{hwangbo2019learning,kaufmann2023champion,fazlyab2020safety,o2022neural}. 
In particular, NNs can approximate optimization-based feedback control laws, thereby reducing the online computational burden associated with solving optimization problems \cite{hertneck2018learning,karg2020efficient}. Despite the empirical success of neural network control systems (NNCSs), which incorporate NNs in the feedback loop, establishing formal guarantees on their closed-loop behavior remains challenging. Considerable research efforts have been devoted to stability analysis of NNCSs, with various computational methods developed to establish provable stability guarantees \cite{fabiani2022reliably,samanipour2023stability,schwan2023stability,zhang2025robust,zhang2026data}. Reachability analysis of NNCSs has also received substantial attention, with the aim of characterizing the sets of states reachable under the closed-loop dynamics \cite{everett2021reachability,jafarpour2024efficient,zhang2024reachability,yin2021stability}. Another fundamental property of NNCSs is the forward invariance of prescribed sets, which ensures that trajectories starting within a set remain in it for all future time steps. 
Forward invariance is central to many problems in control theory, including safety verification \cite{prajna2007framework}, characterization of regions of attraction in stability analysis \cite{blanchini1999set}, and constrained control \cite{rawlings2017model,ames2016control}. However, the nonlinear and compositional structure of NNs makes verifying forward invariance particularly challenging. This motivates the development of computationally efficient methods for formally verifying forward invariance of prescribed sets under NN-controlled closed-loop dynamics.

\subsection{Related Work} \label{sec:intro-background}

Forward invariance, also known as positive invariance, is a fundamental concept in control theory~\cite{blanchini1999set}.
Existing approaches for discrete-time systems include LP-based invariance conditions for linear systems~\cite{bitsoris1988positive}, invariant-set computation using linear immersion and Bellman-type equations for nonlinear systems~\cite{wang2023computation,xue2022robust}, and predecessor-based methods for piecewise-affine systems with explicitly specified polyhedral regions~\cite{rakovic2004computation}. Although methods for nonlinear systems may, in principle, be applied to NNCSs, their computational implementation can be challenging due to the complexity of the closed-loop dynamics. In particular, a linear plant controlled by a ReLU NN yields piecewise-affine dynamics with regions implicitly determined by the network's activation patterns, whose number can grow exponentially with network depth~\cite{montufar2014number}. Existing approaches to NNCS invariance verification often employ optimization techniques to establish stability or invariance guarantees. For example, semidefinite programming (SDP) has been used to certify ellipsoidal invariant sets and regions of attraction~\cite{yin2021stability}, mixed-integer linear programming (MILP) to verify constraint satisfaction and polytope invariance~\cite{karg2020stability}, and mixed-integer methods to certify stability and associated invariant regions~\cite{schwan2023stability}.

Forward invariance verification can be formulated as a set containment problem by requiring the one-step forward reachable set to be contained in the prescribed candidate invariant set. When the candidate set is convex, this condition is equivalent to containment of the convex hull of the reachable set. The computational complexity of set containment depends strongly on the set representations \cite{althoff2021set}. For polytopes represented by half-spaces (H-polytopes) or vertices (V-polytopes), H-in-H, V-in-H, and V-in-V containment can be decided in polynomial time, whereas H-in-V containment is co-NP-complete~\cite{freund1985complexity}. For AH-polytopes, which are affine images of H-polytopes, \cite{sadraddini2019linear} derive a linear programming (LP)-based sufficient containment condition directly on AH-polytope representations. For constrained zonotopes (CZs), containment verification remains computationally challenging, since even zonotope-in-zonotope containment is co-NP-complete~\cite{kulmburg2021containment,kulmburg2025approximability}. Existing approaches convert CZs into AH-polytopes and apply the corresponding LP-based containment conditions~\cite{yang2022efficient,raghuraman2022set}. However, these conversions are not unique and may lead to containment certificates with different degrees of conservatism.

Convex-hull construction is another fundamental computational problem in forward invariance verification. For a finite union of polytopes, the disjunctive formulation of~\cite{balas1998disjunctive} represents its convex hull as the projection of a higher-dimensional polyhedron using auxiliary variables and convex-combination weights. For CZs, \cite{raghuraman2022set} derive an exact CZ representation of the convex hull of two CZs, which can be applied recursively to finite unions but may lead to substantial growth in representation complexity. Hybrid zonotopes (HZs) extend CZs by introducing binary factors, enabling compact representations of finite unions of CZs~\cite{bird2023hybrid}. However, an HZ may implicitly represent exponentially many CZs, making explicit enumeration and recursive  convex-hull operations computationally demanding. Alternatively, relaxing all binary factors of an HZ yields a CZ over-approximation that does not necessarily coincide with its convex hull. Recently, \cite{glunt2025sharp} investigate sharp HZ representations, whose continuous relaxations coincide with their convex hulls, and employ the reformulation-linearization technique (RLT) to construct progressively tighter relaxations that recover the exact convex hull at the full level.


\subsection{Contributions} \label{sec:intro-contributions}

In this work, we develop a systematic approach to verifying forward invariance of prescribed CZs for discrete-time NNCSs with ReLU-activated feedforward neural network (FNN) controllers. 
The main contributions are summarized as follows.
\begin{itemize}
    \item We derive optimization-based conditions for CZ-in-CZ containment directly in the CZ factor spaces, including an exact MILP and sufficient LP conditions. We further establish conditions under which the LP tests become necessary and sufficient, derive a reduced LP formulation, and compare the proposed conditions with existing AH-polytope-based methods.

    \item We develop a nested hierarchy of CZ over-approximations of the convex hull of an HZ. Each level admits an explicit CZ representation obtained through a lift-and-project construction with selected binary restrictions, and the hierarchy recovers the exact convex hull at the final level.

    \item We develop a sound, complete, and finitely terminating algorithm for verifying forward invariance of prescribed CZs for ReLU-activated NNCSs. 
\end{itemize}

The remainder of this paper is organized as follows.
Section~\ref{sec:pre} introduces the notation, preliminaries, and problem formulation. 
Section~\ref{sec:cz-in-cz} develops optimization-based conditions for CZ containment, analyzes their necessity and sufficiency, and compares them with the AH-polytope-based approach of~\cite{sadraddini2019linear}. Section~\ref{sec:hz-exact-hull} constructs a hierarchy of CZ over-approximations of the convex hull of an HZ. Section~\ref{sec:verify_FI} derives an exact HZ representation of the one-step forward reachable set (FRS)  and presents the forward invariance verification algorithm. Section~\ref{sec:concl} concludes the paper.


\section{Preliminaries \& Problem Statement}
\label{sec:pre}
\subsection{Notation}
The sets of real and non-negative real numbers are denoted by $\mathbb R$ and $\mathbb R_{\geq 0}$, respectively.
For an integer \(n\geq1\), denote \([n]=\{1,\ldots,n\}\).
The vector of all ones in $\mathbb R^n$ is denoted by $\bm{1}_n$ or $\mathbf1$ for brevity. The $n \times n$ identity matrix is denoted by $I_{n}$.
The \(i\)-th standard basis vector is denoted by \(e_i\), with its dimension inferred from context; when necessary, we write \(e_{i,n}\in\mathbb R^n\) to specify its dimension explicitly. For a matrix $A \in \mathbb{R}^{n\times m}$, 
$\operatorname{range}(A)$ and $\operatorname{ker}(A)$ denote its column-space and null-space, respectively, while $A^\top$ and $A^\dagger$ denote its transpose and Moore-Penrose inverse, respectively.
For a vector $x$ and a matrix $A$, we denote their entries by $x_i$ and $A_{ij}$, respectively. When the vector or matrix symbol already contains a subscript, we use parentheses to distinguish entry indices from existing subscripts, e.g., $(\xi_x)_i$ and $(G_x)_{ij}$.
For a subspace $W \subseteq \mathbb R^d$, $W^\perp$ denotes its orthogonal complement in $ \mathbb R^d$. For matrices $A$ and $B$ with compatible dimensions, $[A, {B}]$ and $[{A};{B}]$ denote their horizontal and vertical concatenations, respectively. Given a sequence of matrices $A_1,\cdots, A_N$, $\operatorname{blkdiag}_{k=1}^N(A_k)$ denotes the block-diagonal matrix with diagonal blocks $A_1,\cdots,A_N$ in that order and zero
off-diagonal blocks. Given a set $\mathcal{X}\subset \mathbb{R}^n$, its affine transformation under a matrix $A$ and a vector $b$ is defined as ${A}\mm{X}+{b} = \{{Ax} + {b} \mid {x} \in \mm{X}\}$. The convex hull and affine hull of $\mathcal{X}$ are denoted by \(\operatorname{conv}(\mathcal X)\) and \(\operatorname{aff}(\mathcal X)\), respectively. The projection of $\mathcal X$ onto the coordinates indexed by \(x\) is denoted by \(\operatorname{proj}_x(\mathcal X )\).

\subsection{Preliminaries}

A \emph{polyhedron} $\mathcal P \subset \mathbb R^n$ is the intersection of finitely many closed half-spaces and can be represented as $\mathcal P = \{x \in \mathbb R^n \mid Hx \leq h\}$, where $H \in \mathbb R^{n_h\times n}$ and $h \in \mathbb{R}^{n_h}$ define the half-space constraints. A bounded polyhedron is called a \emph{polytope}.

\begin{definition}  \cite[Definition 3]{scott2016constrained} \label{def:CZ}
    A set $\mathcal{Z} \subset \mathbb{R}^n$ is a \emph{constrained zonotope} if there exists $\langle {G}, {c}, {A}, {b}\rangle\in \mathbb{R}^{n \times m}\times\mathbb{R}^n \times \mathbb{R}^{q \times m} \times$ $\mathbb{R}^{q}$ such that $\mathcal{Z} :=\left\{c+G\xi\;\middle|\; \xi\in\Xi(A,b)\right\}$, 
    where 
\begingroup
\setlength{\abovedisplayskip}{3pt}  
\setlength{\belowdisplayskip}{3pt}
$$
\Xi(A,b):=\left\{\xi\in\mathbb{R}^{m}\;\middle|\;
\|\xi\|_{\infty}\leq 1,\ A\xi=b\right\}.
$$ 
\endgroup
\end{definition} 

The constrained generator representation of $\mm{Z}$ is given by $\mm{Z} = \czz{}{}$, where the columns of ${G}$ are called generators and $\xi$ is called the factor vectors. 

In this work, we represent the candidate invariant set as a CZ because CZs can represent arbitrary polytopes and admit efficient, closed-form expressions for set operations used in NNCS analysis, including affine transformations, Minkowski sums, and generalized intersections~\cite{scott2016constrained,zhang2022safety,czbackward,zhang2025safe,rego2025novel,vinod2025projection}. 

The nonemptiness of a CZ can be verified by an LP.

\begin{lemma}\cite[Proposition 2]{scott2016constrained}\label{lemmaCZempty}
For every $\mm{Z} = \czz{}{}$, \begingroup
\setlength{\abovedisplayskip}{3pt}  
\setlength{\belowdisplayskip}{3pt}
$$
\mm{Z}\neq \emptyset\Leftrightarrow \min\{\|\xi\|_\infty: A\xi=b\}\leq 1.
$$ 
\endgroup
\end{lemma}






\begin{definition}\cite[Definition 3]{bird2023hybrid}\label{def:HZ}
A set $\Zc \subset\mathbb{R}^n$ is a \emph{hybrid zonotope} if there exist ${c} \in \mathbb{R}^{n}$, ${G}^c \in \mathbb{R}^{n \times m}$, $G^b\in \mathbb{R}^{n \times n_{b}}$, $A^c \in \mathbb{R}^{q\times{m}}$, $A^b \in\mathbb{R}^{q\times{n_b}}$, $b \in \mathbb{R}^{q}$ such that 
$\mathcal{Z}=\{ G^c  {\xi}^c+G^b {\xi}^b+c \mid  \|{\xi}^c\|_\infty \leq 1, {\xi}^b\in\{-1,1\}^{n_{b}},  A^c{\xi}^c+A^b {\xi}^b=b\}$. 
\end{definition}

The hybrid constrained generator representation of $\mathcal{Z}$ is given by $\mathcal{Z}= \hz{}$. In this representation, $c$ is the center, the columns of $G^c$ and $G^b$ are the continuous and binary generators, respectively, and $\xi^c$ and $\xi^b$ are the continuous and binary factor vectors, respectively. 
An HZ with $n_b$ binary generators is equivalent to the union of $2^{n_b}$ constrained zonotopes \cite[Theorem 5]{bird2023hybrid}.

HZs have been used for reachability analysis of NNCSs~\cite{siefert2022robust,siefert2025reachability,zhang2023reachability,zhang2025efficient,zhang2023backward,zhang2024hybrid,zhang2026forward}. In particular, HZ-based methods exploit mixed-integer representations of ReLU activation functions to construct exact representations of NN graph sets. These representations enable exact and approximate computation of forward reachable sets~\cite{zhang2023reachability,zhang2025efficient}, as well as efficient computation of backward reachable sets~\cite{zhang2023backward,zhang2024hybrid,zhang2026forward}, for NNCSs.







\subsection{Problem Statement}
Consider the following discrete-time NNCS: 
\begingroup
\setlength{\abovedisplayskip}{3pt}  
\setlength{\belowdisplayskip}{3pt}
\begin{equation}
        x(t+1)=Ax(t)+Bu(t),
    \label{eq:nncs}
\end{equation}
\endgroup
where $A\in\R^{n_x\times n_x}$ and  $B\in\R^{n_x\times n_u}$ are the system matrices, $x(t)\in\R^{n_x}$ is the state,  and $u(t)=\pi(x(t))$ is the control input parameterized by an $\ell$-layer FNN  $\pi:\R^{n_x}\to\R^{n_u}$. For each layer $i\in[\ell]$ in $\pi$, let $W^{(i-1)}$ and $v^{(i-1)}$ denote its weight matrix and bias vector, respectively, and let  $x^{(i)}\in\R^{n_{i}}$ denote its neuron. For $i=1,\dots,\ell-1$, 
$x^{(i)}= {\phi}({z}^{(i)}) = {\phi}( W^{(i-1)}x^{(i-1)}+  v^{(i-1)}), $
where $x^{(0)} = x(t)$, ${z}^{(i)}$ denotes the pre-activation vector, and ${\phi}$ applies the ReLU activation function \(\operatorname{ReLU}(z):=\max\{0,z\}\) componentwise. In the last layer, only the affine map is applied, yielding ${{\pi}}(x(t)) = x^{(\ell)} = W^{(\ell-1)}x^{(\ell-1)}+v^{(\ell-1)}.$

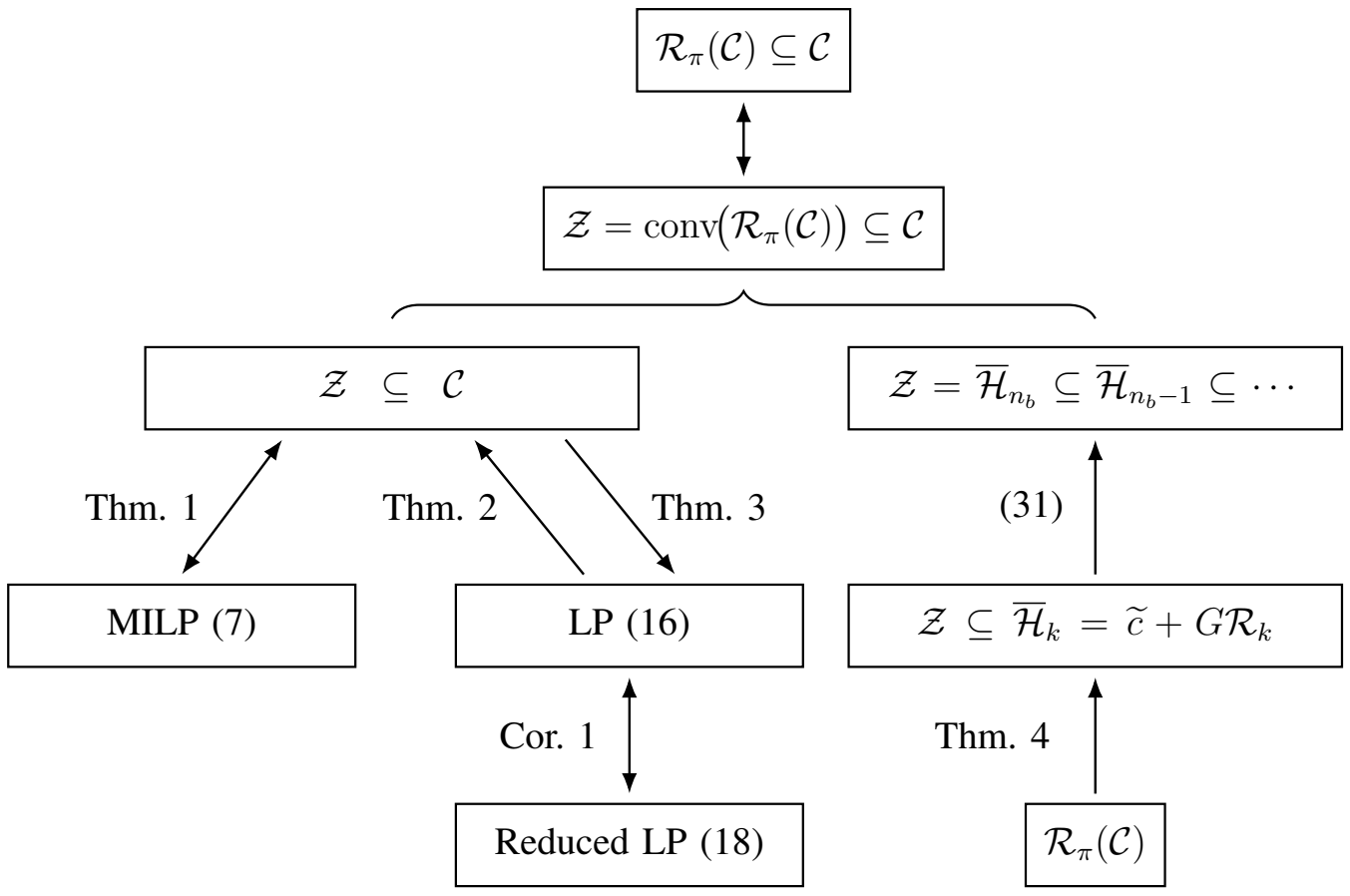
\begin{figure}[!t]
\centering
\resizebox{\linewidth}{!}{%
\begin{tikzpicture}[
  font=\large,
  box/.style={draw, line width=0.7pt, minimum height=9mm,
    text height=3.5mm,text depth=1.5mm,
    inner xsep=2mm,inner ysep=1.5mm,align=center,fill=white},
  method/.style={box,text width=34mm},
  arrow/.style={->,>=Latex,line width=0.75pt},
  equiv/.style={<->,>=Latex,line width=0.75pt},
  note/.style={font=\large,align=center,inner sep=1pt}
]

\node[box] (invariance) at (-0.75,0.4)
  {$\mathcal R_\pi(\mathcal C)\subseteq\mathcal C$};

\node[box] (convex) at (-0.75,-1.55)
  {$\mathcal Z=\operatorname{conv}\!\bigl(\mathcal R_\pi(\mathcal C)\bigr)
    \subseteq\mathcal C$};

\node[box,text width=50mm] (containment) at (-4.6,-3.3)
  {$\mathcal Z\subseteq\mathcal C$};

\node[method] (milp) at (-6.9,-5.9)
  {MILP \eqref{eq:cz-containment-exact-milp}};

\node[method] (lp) at (-2.0,-5.9)
  {LP \eqref{eq:LP_origin}};

\node[method] (simplified) at (-2.0,-8.3)
  {Reduced LP \eqref{eq:LP_reduced}};

\node[box,text width=50mm] (hierarchy) at (3.1,-3.3)
  {$\mathcal Z=\overline{\mathcal H}_{n_b}
    \subseteq\overline{\mathcal H}_{n_b-1}\subseteq\cdots$};

\node[box,text width=50mm] (relaxation) at (3.1,-5.9)
  {$\mathcal Z\subseteq\overline{\mathcal H}_k
    =\widetilde c+G\mathcal R_k$};

\node[box] (reachable) at (3.1,-8.3)
  {$\mathcal R_\pi(\mathcal C)$};

\draw[equiv] ([yshift=-1mm]invariance.south)
  -- ([yshift=1mm]convex.north);

\coordinate (braceleft) at ($(containment.north)+(0,3mm)$);
\coordinate (braceright) at ($(hierarchy.north)+(0,3mm)$);

\draw[decorate,decoration={brace,amplitude=3mm},line width=0.7pt]
  (braceleft) -- (braceright);

\draw[equiv] ([xshift=-12mm,yshift=-1mm]containment.south)
  -- node[note,left=3mm] {Thm.~\ref{thm:MILP_exact}}
  ([yshift=1mm]milp.north);

\coordinate (A3) at ([xshift=9mm,yshift=-1mm]containment.south);
\coordinate (B3) at ([xshift=-5mm,yshift=1mm]lp.north);
\coordinate (A2) at ($(A3)+(10mm,0)$);
\coordinate (B2) at ($(B3)+(10mm,0)$);

\draw[arrow] (B3) -- (A3);
\draw[arrow] (A2) -- (B2);

\coordinate (mid3) at ($(A3)!0.5!(B3)$);
\coordinate (mid2) at ($(A2)!0.5!(B2)$);

\node[note,anchor=east] at ($(mid3)+(-3mm,0)$)
  {Thm.~\ref{thm:cz-containment-sufficient}};

\node[note,anchor=west] at ($(mid2)+(3mm,0)$)
  {Thm.~\ref{thm:cz-containment-exact}};

\draw[equiv] ([yshift=-1mm]lp.south)
  -- node[note,left=3mm] {Cor.~\ref{cor:reduced-containment}}
  ([yshift=1mm]simplified.north);

\draw[arrow] ([yshift=1mm]relaxation.north)
  -- node[note,left=3mm] {\eqref{eqHk}}
  ([yshift=-1mm]hierarchy.south);

\draw[arrow] ([yshift=1mm]reachable.north)
  -- node[note,left=3mm]
  {Thm.~\ref{thm:identity_factor_one_shot_CZ}
    }
  ([yshift=-1mm]relaxation.south);

\end{tikzpicture}%
}\vskip -1mm
\caption{
Overview of the main theoretical results.
The left and right branches address Problems~\ref{prob2}
and~\ref{prob3}, respectively, and their results are combined
to solve Problem~\ref{prob1}.}
\label{fig:czincz_result_illu}
\end{figure}

In this work, we investigate the following problem.
\begin{problem} \label{prob1}
Given a nonempty CZ $\Cset = \czz{c}{}$, determine whether it is forward invariant under the NNCS \eqref{eq:nncs}, i.e., $\forall x(t)\in\Cset
    \Longrightarrow
    x(t+1)\in\Cset$.
\end{problem}

To address Problem~\ref{prob1}, we exploit the equivalence between forward invariance and containment of the one-step FRS in the candidate invariant set. Since CZs are convex, replacing the FRS with its convex hull preserves the containment condition. Specifically, the following equivalences hold:
\begingroup
\setlength{\abovedisplayskip}{3pt}  
\setlength{\belowdisplayskip}{3pt}
\begin{align}
\mbox{CZ}\;\mathcal C \text{ is forward invariant}&\iff
    \mathcal R_\pi(\mathcal C)\subseteq\mathcal C \label{setcontain} \\
    &\iff
    \operatorname{conv}(\mathcal R_\pi(\mathcal C))
    \subseteq\mathcal C
    \label{eq:invariance_condition}
\end{align}
\endgroup
where $\mathcal R_\pi(\mathcal C):=
\left\{
Ax+B\pi(x) \mid
    x\in\Cset
\right\}$ is the \emph{one-step FRS} of $\mathcal C$ under \eqref{eq:nncs}. The first equivalence in \eqref{setcontain} follows directly from the definition of forward invariance: every state $x(t)$ in $\mathcal C$ has its successor $x(t+1)$ in $\mathcal C$, ensuring that every trajectory starting in $\mathcal C$ remains in $\mathcal C$ for all future time \cite{blanchini1999set}. The second equivalence in \eqref{eq:invariance_condition} follows from the fact that, for any nonempty set $\mathcal X\subseteq\mathbb R^{n_x}$, $\mathcal X\subseteq\mathcal C$ if and only if $\operatorname{conv}(\mathcal X)\subseteq\mathcal C$. To see this, suppose $\mathcal X\subseteq\mathcal C$. For any $z\in\operatorname{conv}(\mathcal X)$, there exist $p\geq1$,  $x_1,\ldots,x_p\in\mathcal X$, and $\lambda_1,\ldots,\lambda_p\geq0$ with $\sum_{i=1}^{p}\lambda_i=1$, such that $ z=\sum_{i=1}^{p}\lambda_i x_i$. Since $x_i\in\mathcal C,\forall i$ and $\mathcal C$ is convex, $z\in\mathcal C$, implying  $\operatorname{conv}(\mathcal X)\subseteq\mathcal C$.
Conversely, if $\operatorname{conv}(\mathcal X)\subseteq\mathcal C$, then $\mathcal X\subseteq\operatorname{conv}(\mathcal X) \subseteq\mathcal C$. 

Based on \eqref{setcontain} and \eqref{eq:invariance_condition}, we decompose Problem \ref{prob1} into the following two subproblems.
\begin{problem}\label{prob2}
Given two CZs   
\begingroup
\setlength{\abovedisplayskip}{3pt}  
\setlength{\belowdisplayskip}{3pt}
\begin{align}
    \mathcal{X}=\langle G_x,c_x,A_x,b_x\rangle,
    \
    \mathcal{Y}=\langle G_y,c_y,A_y,b_y\rangle,
    \label{eq:inner-outer-cz}
\end{align}
\endgroup
where $G_x\in\mathbb{R}^{n\times m_x}$,
$c_x\in \mathbb{R}^n$,
$A_x\in\mathbb{R}^{q_x\times m_x}$, $b_x \in \mathbb{R}^{q_x}$, 
$G_y\in\mathbb{R}^{n\times m_y}$, $c_y\in \mathbb{R}^n$,
$A_y\in\mathbb{R}^{q_y\times m_y}$, and $b_y \in \mathbb{R}^{q_y}$,  establish a necessary and sufficient condition for $\mathcal X \subseteq \mathcal Y$. 
\end{problem}

\begin{problem}\label{prob3}
Given the NNCS \eqref{eq:nncs} with an $\ell$-layer FNN $\pi$ and a CZ $\Cset = \czz{c}{}$, determine an exact CZ representation of $\operatorname{conv}(\mathcal R_\pi(\mathcal C))$.
\end{problem}

To address Problem~\ref{prob2}, we develop optimization-based conditions for CZ containment in Section~\ref{sec:cz-in-cz}. To address Problem~\ref{prob3}, we construct a hierarchy of CZ over-approximations of the convex hull of an HZ in Section~\ref{sec:hz-exact-hull}, exploiting the fact that the FRS $\mathcal R_\pi(\mathcal C)$ can be represented exactly as an HZ. 
Finally, we combine these results to solve Problem~\ref{prob1} in Section~\ref{sec:verify_FI}. An overview of the main results is provided in Fig.~\ref{fig:czincz_result_illu}.

\section{Optimization-Based Conditions for Constrained Zonotope Containment}
\label{sec:cz-in-cz}

In this section, we develop optimization-based conditions for CZ containment, analyze their necessity and sufficiency, and compare them with the AH-polytope-based approach.

\subsection{Exact MILP Formulation for CZ Containment}

Consider the two CZs $\mathcal{X}$ and $\mathcal{Y}$ defined in \eqref{eq:inner-outer-cz}, and let $\Xi_x=\Xi(A_x,b_x), \ \Xi_y=\Xi(A_y,b_y)$. We make the following non-emptiness assumption on $\Xi_x$ and $\Xi_y$, which is equivalent to requiring that $\mathcal X$ and $\mathcal Y$ be nonempty. 
\begin{assumption} \label{assump:nonempty}
$\Xi_x\neq\emptyset$ and $\Xi_y\neq\emptyset$. 
\end{assumption}

By definition, the following equivalence holds: 
\begingroup
\setlength{\abovedisplayskip}{3pt}  
\setlength{\belowdisplayskip}{3pt}
\begin{equation}
    \mm X \subseteq \mm Y \iff 
    \begin{aligned}
        &\forall\xi_x \in\Xi_x, \;
    \exists\xi_y\in\Xi_y\!: \\
    &
    c_x+G_x\xi_x=c_y+G_y\xi_y.
    \end{aligned}
    \label{eq:iff}
\end{equation}
\endgroup
The following lemma reformulates a necessary and sufficient condition  in \eqref{eq:iff}  as a bilevel optimization problem. The proof is provided in Appendix~\ref{app:proof-lem1}.
\begin{lemma} \label{lem:cz-containment-max-min}
Consider the two CZs $\mathcal{X}$ and $\mathcal{Y}$ defined in~\eqref{eq:inner-outer-cz} and suppose 
Assumption~\ref{assump:nonempty} holds. The following bilevel optimization problem
\begingroup
\setlength{\abovedisplayskip}{3pt}  
\setlength{\belowdisplayskip}{3pt}
    \begin{align}
        V_{\mathrm{bi}}:=\max_{\xi_x\in\Xi_x} \min_{\|\xi_y\|_\infty\le1} \|P_y\xi_y-h(\xi_x)\|_\infty, \label{eq:cz-containment-max-min}
\end{align}
\endgroup
where $P_y = [G_y; A_y]$ and $h(\xi_x) = [G_x \xi_x + c_x - c_y; b_y]$, is always feasible and attains its optimal value. Moreover, $\mathcal X \subseteq \mathcal Y$ if and only if $V_{\mathrm{bi}}= 0$.
\end{lemma}

\begin{remark}
Lemma~\ref{lem:cz-containment-max-min} admits a geometric interpretation. Let $\widehat{\mathcal X}=\{h(\xi_x)\mid \xi_x\in\Xi_x\}$ and $\widehat{\mathcal Y} =\{P_y\xi_y\mid \|\xi_y\|_\infty\le1\}$. Then $V_{\mathrm{bi}}$ in~\eqref{eq:cz-containment-max-min}
equals the directed Hausdorff distance induced by the infinity norm from $\widehat{\mathcal X}$ to $\widehat{\mathcal Y}$. Consequently, $V_{\mathrm{bi}}=0$ if and only if $\widehat{\mathcal X}\subseteq\widehat{\mathcal Y}$, which is equivalent to $\mathcal X\subseteq\mathcal Y$.

\end{remark}

The bilevel optimization problem~\eqref{eq:cz-containment-max-min} can be reformulated as an MILP. Specifically, consider the following MILP:
\begingroup
\setlength{\abovedisplayskip}{3pt}  
\setlength{\belowdisplayskip}{3pt}
\begin{subequations}
\label{eq:cz-containment-exact-milp}
\begin{align}
V_{\mathrm{MILP}}:= & \max_{\substack{
\xi_x,\xi_y,t,\mu,\nu,\alpha,\beta,\\
a^+,a^-,s^+,s^-,z^+,z^-,w^+,w^-
}}\quad t\\
\mathrm{s.t.}\quad
&A_x\xi_x=b_x,\quad
-\mathbf1\le\xi_x\le\mathbf1, \label{eq:cz-containment-exact-start}\\
&0\le t\le D,\\
&s^+=t\mathbf1-P_y\xi_y+h(\xi_x),\label{eq:cz-containment-exact-kktstart}\\
&s^-=t\mathbf1+P_y\xi_y-h(\xi_x),\\
&a^+=\mathbf1-\xi_y,\quad
a^-=\mathbf1+\xi_y, \label{eq:cz-containment-exact-slackend}\\
&P_y^\top(\alpha-\beta)+\mu-\nu=0,\label{eq:cz-containment-exact-dualstart}\\
&\mathbf1^\top(\alpha+\beta)=1, \label{eq:cz-containment-exact-kktend}\\
&0\le\alpha_i\le z_i^+,\quad
0\le s_i^+\le L_i(1-z_i^+), \label{eq:cz-containment-exact-milp-bigMstart}\\
&0\le\beta_i\le z_i^-,\quad
0\le s_i^-\le L_i(1-z_i^-),\\
&0\le\mu_j\le C_jw_j^+,\quad
0\le a_j^+\le2(1-w_j^+),\\
&0\le\nu_j\le C_jw_j^-,\quad
0\le a_j^-\le2(1-w_j^-),\\
&z_i^+,z_i^-\in\{0,1\}, \quad w_j^+,w_j^-\in\{0,1\} \\
& i \in [n+q_y],
\quad j \in [m_y] \label{eq:cz-containment-exact-milp-bigMend}.
\end{align}
\end{subequations}
\endgroup
where $\xi_x\in\mathbb R^{m_x}$, $\xi_y\in\mathbb R^{m_y}$, $t\in\mathbb R$, $s^+,s^-,\alpha,\beta\in\mathbb R^{n+q_y}$, $a^+,a^-,\mu,\nu\in\mathbb R^{m_y}$, $D=\max_i H_i$ with
\begingroup
\setlength{\abovedisplayskip}{3pt}  
\setlength{\belowdisplayskip}{3pt}
\[
H_i=
\begin{cases}
\displaystyle
\sum_{j=1}^{m_x}|(G_x)_{ij}|
+|(c_x)_i-(c_y)_i|,
&1\le i\le n,\\[1ex]
|(b_y)_{i-n}|,
&n<i\le n+q_y,
\end{cases}
\]
\endgroup
and $L_i=D+\sum_{j=1}^{m_y}|(P_y)_{ij}|+H_i, \ C_j=\max_i|(P_y)_{ij} |.$ 

\begin{remark}\label{remarkmilp}
The MILP~\eqref{eq:cz-containment-exact-milp} has $n_c^{\mathrm{MILP}} \!=\! 4n + 4q_y + m_x + 5m_y + 1$ continuous variables and $n_b^{\mathrm{MILP}} \!=\! 2n+2q_y+2m_y$ binary variables. Thus, its number of binary variables depends only on the state dimension $n$ and the CZ representation of $\mathcal Y$. 
\end{remark}

The following theorem establishes the equivalence between $V_{\mathrm{bi}}$ and $V_{\mathrm{MILP}}$, thereby providing an \emph{exact} MILP-based condition for CZ containment $\mathcal X \subseteq \mathcal Y$. The proof relies on the Karush–Kuhn–Tucker (KKT) conditions and a big-M formulation and is provided in Appendix~\ref{app:proof-thm1}.
\begin{theorem}
\label{thm:MILP_exact}
Consider the two CZs $\mathcal{X}$ and $\mathcal{Y}$ defined in \eqref{eq:inner-outer-cz} and suppose Assumption~\ref{assump:nonempty} holds. Then, the MILP
\eqref{eq:cz-containment-exact-milp} is feasible, attains its optimal value, and satisfies $V_{\mathrm{MILP}}=V_{\mathrm{bi}}$ where $V_{\mathrm{bi}}$ is given in 
\eqref{eq:cz-containment-max-min}.
Consequently, 
$\mathcal X\subseteq\mathcal Y
\iff V_{\mathrm{MILP}}=0$.
\end{theorem}

Theorem~\ref{thm:MILP_exact} establishes that $\mathcal X \subseteq \mathcal Y$ can be verified exactly by checking whether the optimal value $V_{\mathrm{MILP}}$ of  \eqref{eq:cz-containment-exact-milp} is zero. 
The MILP remains feasible even when $\mathcal X\not\subseteq\mathcal Y$. In this case, $V_{\mathrm{MILP}}>0$, and an optimal solution $\xi_x^\star$ provides a counterexample $c_x+G_x\xi_x^\star\in\mathcal X\setminus\mathcal Y$. 


\subsection{LP-Based Conditions for CZ Containment} \label{sec:LPsufficient}
Although the MILP~\eqref{eq:cz-containment-exact-milp} provides an exact test for $\mathcal X \subseteq \mathcal Y$, its computational cost can be substantial due to the $n_b^{\mathrm{MILP}}$ binary variables, whose number grows with the state dimension and the size of the CZ representation of $\mathcal Y$. 
This motivates the development of more computationally tractable containment conditions.

\subsubsection{LP-Based Sufficient Conditions via a Direct Relaxation of MILP} 
A hierarchy of sufficient conditions can be constructed by partially relaxing the binary constraints in the MILP \eqref{eq:cz-containment-exact-milp}. 
Specifically, let $d_c$ collect all continuous decision variables in
\eqref{eq:cz-containment-exact-milp} and let $d_b\in\{0,1\}^{n_b^{\mathrm{MILP}}}$ collect all binary variables.
Denote by $\mathcal P$ the feasible region obtained from constraints \eqref{eq:cz-containment-exact-start}--\eqref{eq:cz-containment-exact-milp-bigMend} by relaxing  $d_b\in\{0,1\}^{n_b^{\mathrm{MILP}}}$ to $d_b\in[0,1]^{n_b^{\mathrm{MILP}}}$. Choose a nested sequence of index sets $I_0=\emptyset\subset I_1 \subset\cdots \subset I_{n_b^{\mathrm{MILP}}}=\{1,\ldots,n_b^{\mathrm{MILP}}\}$ with $|I_k|=k$, and define 
\begingroup
\setlength{\abovedisplayskip}{3pt}  
\setlength{\belowdisplayskip}{3pt}
\begin{align} \label{eq:Uk}
    U_k =
    \max_{d_c,d_b}
    \left\{
        t \;\middle|\;
        \mat{d_c \\ d_b}\in\mathcal P, \
        (d_b)_i\in\{0,1\}, \ i\in I_k
    \right\}.
\end{align}
\endgroup
Thus, $U_k$ retains the integrality constraints on $k$ selected variables while relaxing the remaining $n_b^{\mathrm{MILP}}-k$ variables.
Since the feasible regions of $U_k$ are nested and shrink as $k$ increases, the optimal values satisfy
\begingroup
\setlength{\abovedisplayskip}{3pt}  
\setlength{\belowdisplayskip}{3pt}
\begin{equation}
\label{eq:cz-containment-bound-hierarchy}
    0\le V_{\mathrm{MILP}}
    =U_{n_b^{\mathrm{MILP}}}\le U_{n_b^{\mathrm{MILP}}-1}\le\cdots\le U_0.
\end{equation}
\endgroup
Consequently, $U_k=0\ (k = 0,1, \cdots, n_b^{\mathrm{MILP}})$ yields a hierarchy of sufficient conditions for  $\mathcal X\subseteq\mathcal Y$ . For $1\le k<n_b^{\mathrm{MILP}}$, $U_k$ is an MILP with fewer binary variables than $V_{\mathrm{MILP}}$ in \eqref{eq:cz-containment-exact-milp}, whereas $U_0$ is an LP. Despite its computational efficiency, the LP relaxation $U_0$ may be overly conservative and fail to certify $\mathcal X \subseteq \mathcal Y$ even when the containment holds, as illustrated by the following example. 
\begin{example} \label{eg:U0_conservative}
Consider $\mathcal X = \mathcal Y = \langle 1, 0,\emptyset,\emptyset\rangle$, both representing the interval $[-1,1]\subseteq \R$. 
Clearly, $\mathcal X \subseteq \mathcal Y$, and the mapping $\xi_y = \xi_x$ satisfies \eqref{eq:iff} for any $\xi_x \in \Xi_x$. However, the assignment $\xi_x = \xi_y = 0$, $t=1$, $s^+ = s^- = 1$, $a^+=a^-=1$, $w^+=w^-=0$, $\alpha = \beta = 0.5$, $\mu = \nu = 0$, $z^+ = z^- = 0.5$ is feasible for the LP relaxation $U_0$ in \eqref{eq:Uk}. Thus, $U_0 \geq 1 >0$, indicating that the LP relaxation $U_0$ fails to certify $\mathcal X \subseteq \mathcal Y$.
\end{example}

\subsubsection{LP-Based Sufficient Conditions via a Global Affine Mapping} 
Example~\ref{eg:U0_conservative} illustrates the conservatism of the direct LP relaxation $U_0$ and motivates an alternative LP-based sufficient condition for CZ containment based on a global affine mapping from $\Xi_x$ to $\Xi_y$.



We first characterize the affine hull of $\Xi_x$ defined as
\begingroup
\setlength{\abovedisplayskip}{3pt}  
\setlength{\belowdisplayskip}{3pt}
\begin{equation}
    \operatorname{aff}(\Xi_x)
    :=\left\{
    \sum_{k=1}^{r}\alpha_k \xi_x^{(k)}\;\middle|\;
    \begin{aligned}
        &r>0,\ \xi_x^{(k)}\in\Xi_x,\\
        &\alpha_k\in\mathbb{R},\ \sum_{k=1}^{r}\alpha_k=1
    \end{aligned}
    \right\}.
    \label{eq:affine-hull-xi-definition}
\end{equation}
\endgroup
We express the box constraints $\|\xi_x\|_\infty \leq 1$  equivalently as $H_{\Xi_x}\xi_x\leq\mathbf{1}_{2m_x}$, where $H_{\Xi_x}=[I_{m_x};-I_{m_x}]$.  
Let $h_j^\top$ denote the $j$-th row of $H_{\Xi_x}$ and define the index set of
box constraints that are active  throughout $\Xi_x$ as $ \mathcal{W}_x:=\left\{j\in\{1,\ldots,2m_x\}\ \middle|\ h_j^\top\xi_x=1, \  \forall \xi_x\in\Xi_x \right\}$.
Then, the standard polyhedral characterization of affine hulls  yields \cite[Section 8.2]{schrijver1986theory}: 
\begingroup
\setlength{\abovedisplayskip}{3pt}  
\setlength{\belowdisplayskip}{3pt}
\begin{equation}
\operatorname{aff}(\Xi_x)
=
\left\{\xi_x\in\mathbb{R}^{m_x}\; \middle|\;
A_x\xi_x=b_x,\;
h_j^\top\xi_x=1,\; \forall j\in\mathcal{W}_x
\right\}.
\label{eq:affine-hull-xi-characterization}
\end{equation}
\endgroup
Thus, $\operatorname{aff}(\Xi_x)$ is characterized by the equality constraints $A_x\xi_x=b_x$ and the box constraints $\|\xi_x\|_\infty \leq 1$ that are active throughout $\Xi_x$.

\begin{figure}[t]
    \centering
    \begin{subfigure}[t]{0.51\linewidth}
        \centering
        \includegraphics[width=\linewidth]{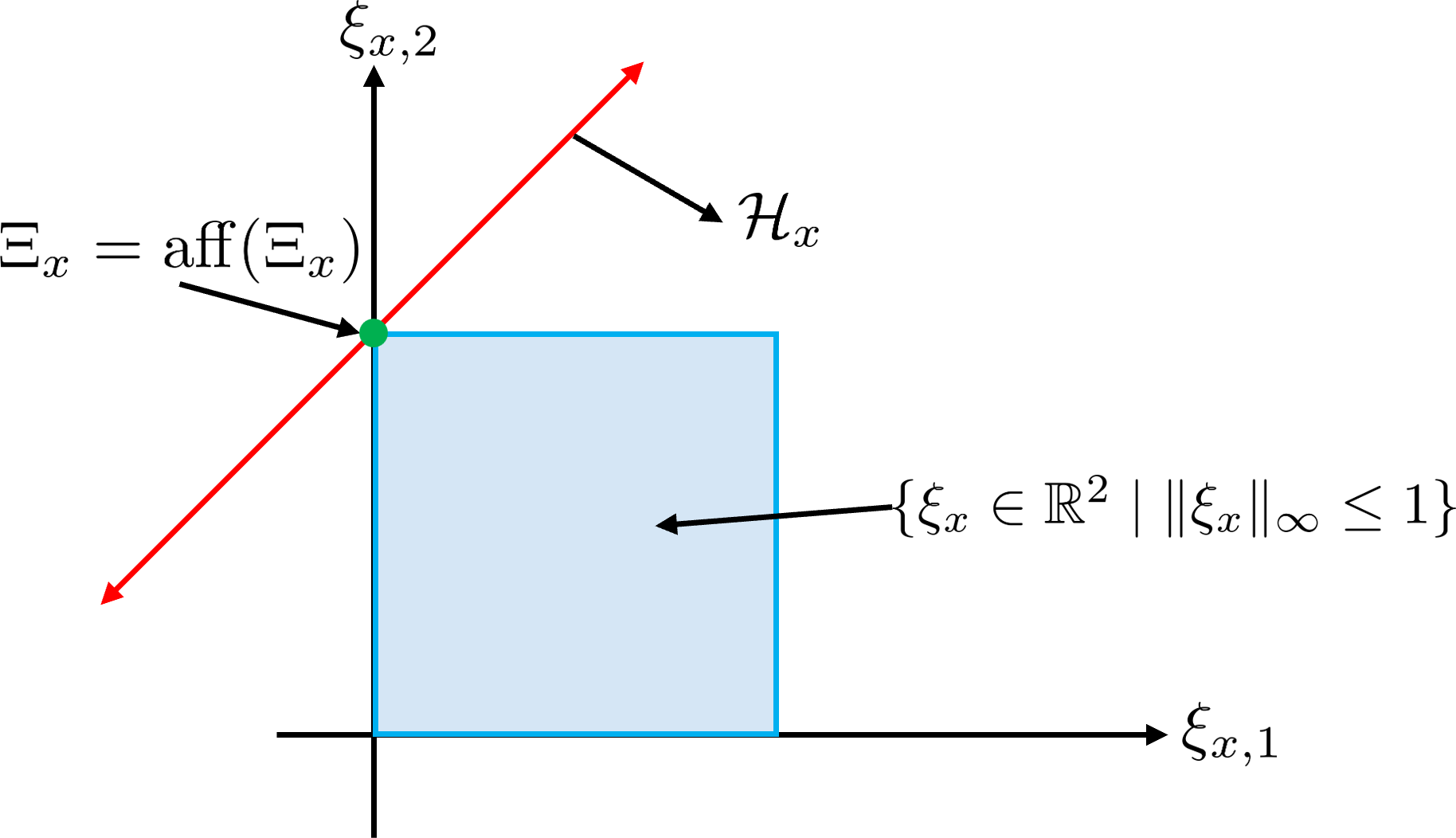}
    \end{subfigure}
    \hfill
    \begin{subfigure}[t]{0.46\linewidth}
        \centering
        \includegraphics[width=\linewidth]{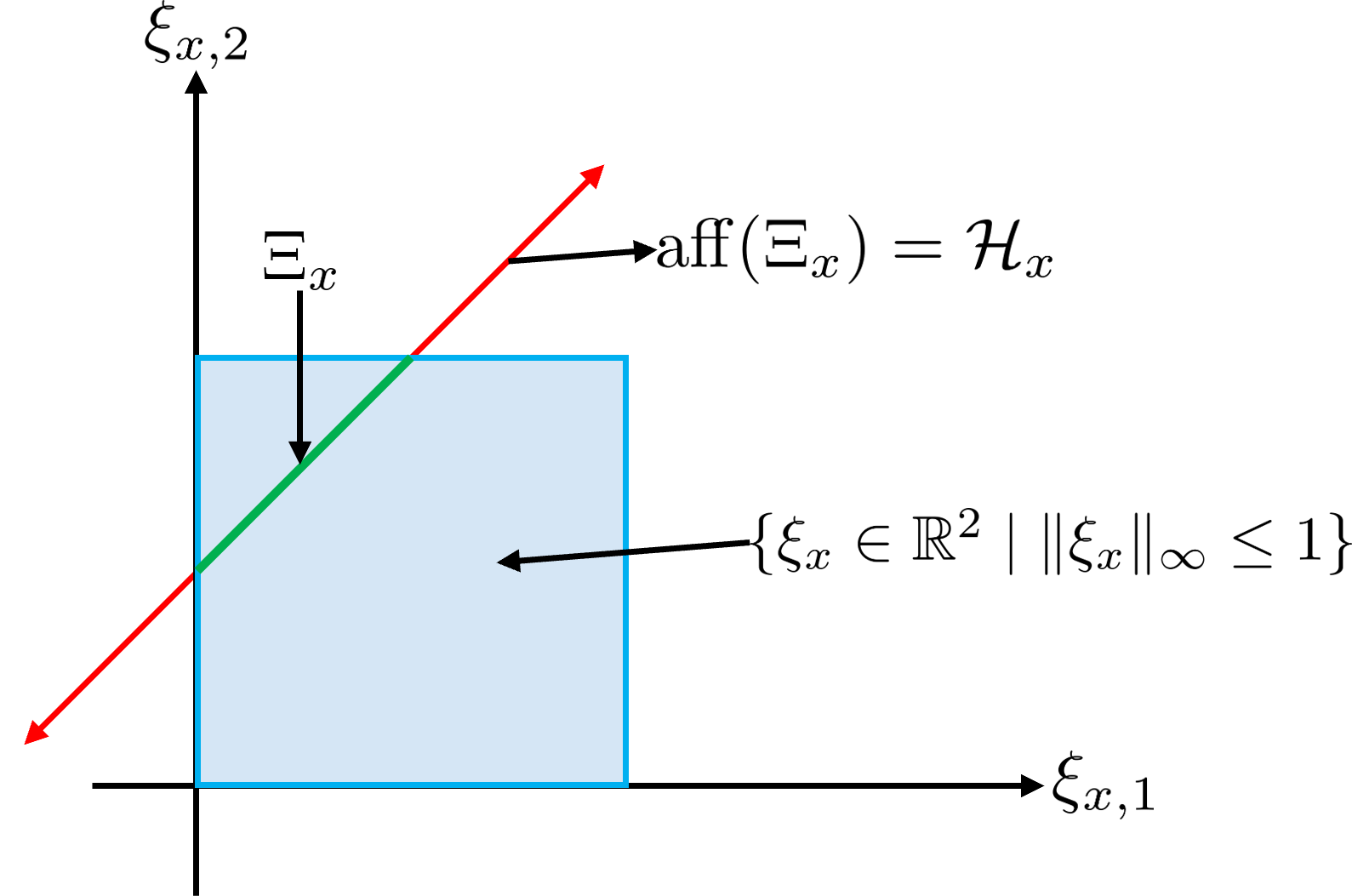}
    \end{subfigure}
    \caption{
    Geometric interpretation of
    Assumption~\ref{assump:affine-hull-condition}. In both plots, the blue region represents the unit box $\mm B_\infty =\{ \xi_x \mid \|\xi_x\|_\infty \leq 1\}$, the red line represents the affine space $\mathcal H_x=\{\xi_x\mid A_x\xi_x=b_x\}$, and the green set represents their intersection $\Xi_x = \mm B_\infty \cap \mm H_x$ as the feasible set. (left) The intersection $\Xi_x$ consists of a single point, yielding $\operatorname{aff}(\Xi_x)\subsetneq\mathcal H_x$. (right) The intersection $\Xi_x$ is a nondegenerate line segment, yielding $\operatorname{aff}(\Xi_x)=\mathcal H_x$.
    }
    \label{fig:affine-hull-assumption}
\end{figure}

Under Assumption~\ref{assump:nonempty}, $\Xi_x$ is nonempty. We further impose the following assumption.
\begin{assumption} \label{assump:affine-hull-condition}
The equality constraints $A_x\xi_x=b_x$ completely characterize the affine hull of $\Xi_x$, i.e., 
\begingroup
\setlength{\abovedisplayskip}{3pt}  
\setlength{\belowdisplayskip}{3pt}
\begin{equation}
    \operatorname{aff}(\Xi_x)=\mathcal{H}_x:=\left\{\xi_x\in\mathbb{R}^{m_x}\mid A_x\xi_x=b_x\right\}.
    \label{eq:affine-hull-condition}
\end{equation}
\endgroup
\end{assumption}
Two tests for verifying Assumption~\ref{assump:affine-hull-condition} are provided in Appendix~\ref{app:assump2}, and its geometric interpretation is illustrated in Fig.~\ref{fig:affine-hull-assumption}. 
In the left plot, $\Xi_x$ consists of a single point, yielding $\operatorname{aff}(\Xi_x)\subsetneq\mathcal H_x$. Assumption~\ref{assump:affine-hull-condition} fails because the box constraints impose additional implicit affine equalities not captured by $A_x\xi_x=b_x$. In contrast, the right plot  shows a nondegenerate line segment $\Xi_x$ satisfying $ \operatorname{aff}(\Xi_x)=\mathcal H_x. $ Under this assumption, all affine identities holding throughout $\Xi_x$ can be characterized solely by the equality constraints $A_x\xi_x=b_x$. 


\begin{remark}
\label{rem:implicit-boundary-elimination}
Any nonempty CZ admits an equivalent representation satisfying Assumption~\ref{assump:affine-hull-condition} by eliminating implicit boundary equalities induced by the box constraints. Suppose $(\xi_{x})_k=s$ for all $\xi_x\in\Xi_x$, where $s\in\{-1,1\}$. Let $g_{x,k}$ and $a_{x,k}$  denote the $k$-th columns of $G_x$ and $A_x$, respectively, and let $G_{x,-k}$ and $A_{x,-k}$ denote the corresponding matrices obtained by removing these columns. Substituting $(\xi_x)_k=s$ yields the equivalent CZ representation
$\mathcal{X}=\left\langle G_{x,-k},\ c_x+s g_{x,k},A_{x,-k},\ b_x-s a_{x,k}\right\rangle$.  
Repeatedly eliminating factor coordinates fixed at the box boundaries until none remain yields an equivalent CZ representation satisfying Assumption~\ref{assump:affine-hull-condition}.

\end{remark}

Lemma \ref{lem:affine-identity} establishes affine identities on $\Xi_x$ useful for subsequent derivations. The proof is provided in Appendix~\ref{app:proof_lem:affine-identity}.
\begin{lemma}
\label{lem:affine-identity}
Suppose Assumptions \ref{assump:nonempty} and \ref{assump:affine-hull-condition} hold. Then, the affine
identity $Fz+g=0$ holds for all $z\in\Xi_x$ if and only if there exists
a matrix $M$ such that $F=MA_x$ and $g=-Mb_x$.
\end{lemma}
Lemma \ref{lem:fixed-affine-reformulation} establishes an exact reformulation of \eqref{eq:iff} for a fixed affine parameterization. Its proof is provided in Appendix~\ref{app:proof-lem:fixed-affine}.

\begin{lemma}
\label{lem:fixed-affine-reformulation}
Consider the two CZs $\mathcal{X}$ and $\mathcal{Y}$ defined in \eqref{eq:inner-outer-cz}, and suppose Assumptions \ref{assump:nonempty}--\ref{assump:affine-hull-condition} hold. For fixed 
$T\in\mathbb{R}^{m_y\times m_x}$ and $d\in\mathbb{R}^{m_y}$, the following statements are equivalent:

\emph{(i)} The affine mapping $\xi_y=T\xi_x+d$ satisfies the following conditions for every $\xi_x\in\Xi_x$:
\begingroup
\setlength{\abovedisplayskip}{3pt}  
\setlength{\belowdisplayskip}{3pt}
\begin{align}
    &c_x+G_x\xi_x = c_y + G_{y}(T\xi_x + d), \label{eq:xeq}\\
    & A_y(T\xi_x + d) = b_y, \label{eq:xiyeq}\\
    & \|T \xi_x + d\|_\infty \leq 1. \label{eq:normeq}
\end{align}
\endgroup

\emph{(ii)} There exist matrices $\Lambda\in\R^{q_y\times q_x}$, $N\in\R^{n\times q_x}$, $U\in\R_{\ge 0}^{2m_y\times m_x}$, $V\in\R_{\ge 0}^{2m_y\times m_x}$, and $W\in\R^{2m_y\times q_x}$ satisfying
\begingroup
\setlength{\abovedisplayskip}{3pt}  
\setlength{\belowdisplayskip}{3pt}
\begin{subequations} \label{eq:LP_origin}
        \begin{align}
&G_x = G_y T + N A_x, \label{eq:thm1}\\
& c_x = c_y + G_y d - N b_x, \label{eq:thm2}\\
& A_yT = \Lambda A_x, \label{eq:thm3}\\
& b_y-A_yd = \Lambda b_x, \label{eq:thm4}\\
& U-V+WA_x = \begin{bmatrix} T\\ -T \end{bmatrix}, \label{eq:thm5}\\
& (U+V)\mt{1} + Wb_x \le \begin{bmatrix} \mt{1}-d\\ \mt{1}+d \end{bmatrix}. \label{eq:thm6}
\end{align}
\end{subequations}
\endgroup
\end{lemma}

Lemma~\ref{lem:fixed-affine-reformulation} establishes that CZ containment under a fixed affine parameterization $\xi_y=T\xi_x+d$ can be characterized exactly by linear constraints whose feasibility can be checked via an LP. As shown in the proof, this equivalence follows from Lemma~\ref{lem:affine-identity} for the equality constraints and LP strong duality for the inequality constraints, under Assumptions~\ref{assump:nonempty}--\ref{assump:affine-hull-condition}. 


The following theorem presents an LP-based sufficient condition for CZ containment.

\begin{theorem} \label{thm:cz-containment-sufficient}
Consider the two CZs $\mathcal{X}$ and $\mathcal{Y}$ defined in \eqref{eq:inner-outer-cz}, and suppose Assumptions~\ref{assump:nonempty}--\ref{assump:affine-hull-condition} hold. If there exist  $T\in\R^{m_y\times m_x}$, $d\in\R^{m_y}$, $\Lambda\in\R^{q_y\times q_x}$, $N\in\R^{n\times q_x}$, $U\in\R_{\ge 0}^{2m_y\times m_x}$, $V\in\R_{\ge 0}^{2m_y\times m_x}$, and $W\in\R^{2m_y\times q_x}$
satisfying \eqref{eq:LP_origin}, then
$\mathcal X\subseteq\mathcal Y$.
\end{theorem}

\begin{proof}
By Lemma~\ref{lem:fixed-affine-reformulation}, conditions \eqref{eq:LP_origin} ensure that $\xi_y=T\xi_x+d$ satisfies \eqref{eq:xeq}--\eqref{eq:normeq} for all $\xi_x\in\Xi_x$. Thus, $T\xi_x+d\in\Xi_y$ and $c_x+G_x\xi_x=c_y+G_y(T\xi_x+d)$ for every $\xi_x\in\Xi_x$. Then, the conclusion $\mathcal X\subseteq\mathcal Y$ follows from \eqref{eq:iff}.
\end{proof}


\begin{example}
Reconsider the two CZs $\mathcal X$ and $\mathcal Y$ in Example \ref{eg:U0_conservative}. The conditions in \eqref{eq:LP_origin} are satisfied by $T=1$, $d=0$, $U=\mat{1\\0}$, and $V=\mat{0\\1}$, thereby certifying $\mathcal X\subseteq\mathcal Y$. This demonstrates that the proposed LP~\eqref{eq:LP_origin} can be less conservative than the direct LP relaxation $U_0$ in~\eqref{eq:Uk}.  
\end{example}

\subsubsection{
LP-Based Necessary and Sufficient Conditions for CZ Containment}
\label{subsec:exactness-equality-locking}
Theorem~\ref{thm:cz-containment-sufficient} provides a sufficient condition for \eqref{eq:iff} by restricting the selection of $\xi_y\in\Xi_y$ for each $\xi_x\in\Xi_x$ to a global affine mapping $\xi_y=T\xi_x+d$. By Lemma~\ref{lem:fixed-affine-reformulation}, the LP conditions~\eqref{eq:LP_origin} exactly characterize the feasibility of such an affine mapping. Thus, the restriction to affine mappings is the only source of conservatism.


We next investigate conditions under which this restriction introduces no conservatism. Specifically, we establish conditions ensuring that the existence of a feasible $\xi_y$ for every $\xi_x\in\Xi_x$ implies a unique affine selection $\xi_y=T\xi_x+d$ on $\Xi_x$, making the LP conditions~\eqref{eq:LP_origin} necessary and sufficient.

\begin{assumption} \label{assump3}
The CZ $\mm Y$ defined in \eqref{eq:inner-outer-cz} satisfies
\begingroup
\setlength{\abovedisplayskip}{3pt}  
\setlength{\belowdisplayskip}{3pt}
\begin{equation}
    \ker(G_y)\cap\ker(A_y)=\{0\}.
    \label{eq:equality-locking}
\end{equation}
\endgroup
\end{assumption}


The following theorem establishes that, under Assumption~\ref{assump3}, the LP conditions~\eqref{eq:LP_origin} are necessary and sufficient for CZ containment. The proof is provided in Appendix~\ref{app:proof-thm:cz-exact}.


\begin{theorem}
\label{thm:cz-containment-exact}
Consider the two CZs $\mathcal{X}$ and $\mathcal{Y}$ defined in \eqref{eq:inner-outer-cz}, and suppose Assumptions~\ref{assump:nonempty}--\ref{assump3} hold. Then $\mathcal X\subseteq\mathcal Y$ if and only if there exist $T,d,\Lambda,N,U,V$ and $W$ satisfying \eqref{eq:LP_origin}.
\end{theorem}

Based on the proof of Theorem~\ref{thm:cz-containment-exact}, the following corollary provides explicit expressions for the affine-map parameters $(T,d)$ and multipliers $(N,\Lambda)$, leading to necessary and sufficient conditions for $\mathcal X\subseteq\mathcal Y$ that can be verified by a \emph{reduced} LP. 
The proof is provided in Appendix~\ref{app:proof-coro1}. 

\begin{corollary}
\label{cor:reduced-containment}
Consider the two CZs $\mathcal{X}$ and $\mathcal{Y}$ in \eqref{eq:inner-outer-cz}, and suppose Assumptions~\ref{assump:nonempty}--\ref{assump3} hold. Let $P_y = [G_y;A_y]$ and partition its pseudoinverse as $P_y^\dagger = [M_1, M_2]$, 
where  $M_1 \in \mathbb R^{m_y\times n}$ and $M_2 \in \mathbb R^{m_y\times q_y}$. Define $T^\star=M_1G_x$, $d^\star= M_1(c_x-c_y)+M_2b_y$, $N^\star=(G_x-G_yT^\star)A_x^\dagger$, and  
$\Lambda^\star=A_yT^\star A_x^\dagger$. 
Then, $\mathcal X\subseteq\mathcal Y$ if and only if both of the following sets of
conditions hold:

\begin{subequations}
\label{eq:LP_reduced}
\emph{(i) Affine Compatibility:}
\begingroup
\setlength{\abovedisplayskip}{3pt}  
\setlength{\belowdisplayskip}{3pt}
\begin{align}
    G_x
    &=
    G_yT^\star+N^\star A_x,
    \label{eq:reduced-state-linear}\\
    c_x
    &=
    c_y+G_yd^\star-N^\star b_x,
    \label{eq:reduced-state-constant}\\
    A_yT^\star
    &=
    \Lambda^\star A_x,
    \label{eq:reduced-parameter-linear}\\
    b_y-A_yd^\star
    &=
    \Lambda^\star b_x.
    \label{eq:reduced-parameter-constant}
\end{align}
\endgroup

\emph{(ii) Box Feasibility:} there exist $U,V\in\mathbb R_{\geq0}^{2m_y\times m_x}$ and $W\in\mathbb R^{2m_y\times q_x}$
such that
\begingroup
\setlength{\abovedisplayskip}{3pt}  
\setlength{\belowdisplayskip}{3pt}
\begin{align}
    U-V+WA_x
    &=
    \begin{bmatrix}
        T^\star\\
        -T^\star
    \end{bmatrix},
    \label{eq:reduced-containment-1}\\
    (U+V)\mathbf 1+Wb_x
    &\leq
    \begin{bmatrix}
        \mathbf 1-d^\star\\
        \mathbf 1+d^\star
    \end{bmatrix}.
    \label{eq:reduced-containment-2}
\end{align}
\endgroup
\end{subequations}
\end{corollary}


Compared with the original LP~\eqref{eq:LP_origin} in Theorem~\ref{thm:cz-containment-exact}, the reduced formulation~\eqref{eq:LP_reduced} requires only checking conditions \eqref{eq:reduced-state-linear}--\eqref{eq:reduced-parameter-constant} and solving an LP with $(U,V,W)$ as decision variables, subject to \eqref{eq:reduced-containment-1}--\eqref{eq:reduced-containment-2}. Alternatively, the latter conditions can be verified by solving $2m_y$ \emph{independent} LPs. Specifically, for each $i\in\{1,\ldots,m_y\}$, consider $\max_{\xi_x\in\Xi_x}\big(T_i^\star\xi_x+(d^\star)_i\big)$ and $\max_{\xi_x\in\Xi_x}\big(-T_i^\star\xi_x-(d^\star)_i\big)$, where $T_i^\star$ denotes the $i$-th row of $T^\star$. Then, conditions \eqref{eq:reduced-containment-1}--\eqref{eq:reduced-containment-2} hold if and only if all $2m_y$ optimal values are at most $1$.

\begin{remark}
\label{rem:unique-selection}
If $\mathcal X\subseteq\mathcal Y$, condition~\eqref{eq:equality-locking} ensures that each $\xi_x\in\Xi_x$ admits a unique feasible  factor vector  $\xi_y$, although the affine coefficients $(T,d)$ representing this mapping need not be unique. Specifically, for any $M\in\mathbb R^{m_y\times q_x}$, the coefficients $\widetilde T=T+MA_x$ and $\widetilde d=d-Mb_x$ satisfy $\widetilde T\xi_x+\widetilde d=T\xi_x+d$ for all $\xi_x\in\Xi_x$.

Nevertheless, the feasibility of the box constraints \eqref{eq:reduced-containment-1}--\eqref{eq:reduced-containment-2} is independent of the choice of affine coefficients.  Let $\overline M=[M;-M]$. If $(U,V,W)$ satisfies these constraints for $(T,d)$, then $(U,V,\widetilde W)$, with  $\widetilde W=W+\overline M$, satisfies the corresponding constraints for $(\widetilde T,\widetilde d)$. The converse follows by replacing $M$ with $-M$. Thus, the box feasibility conditions under $(T^\star,d^\star)$ are equivalent to those for any other coefficient pair $(\widetilde T, \widetilde d)$ representing the same affine mapping on $\Xi_x$.

\end{remark}

\begin{remark}
The equality multipliers $N^\star$ and $\Lambda^\star$ in Corollary~\ref{cor:reduced-containment} are not necessarily unique. Specifically, all solutions to $NA_x=G_x-G_yT^\star$ can be expressed as $N=N^\star+Z_N(I_{q_x}-A_xA_x^\dagger)$, where $Z_N\in\mathbb R^{n\times q_x}$ is arbitrary. Since $\Xi_x\neq\emptyset$ implies $b_x\in\operatorname{range}(A_x)$, we have $(I_{q_x}-A_xA_x^\dagger)A_x=0$ and $(I_{q_x}-A_xA_x^\dagger)b_x=0$. Thus, every such solution satisfies $NA_x=N^\star A_x$ and $Nb_x=N^\star b_x$. The same argument applies to $\Lambda$. Consequently, it suffices to verify conditions \eqref{eq:reduced-state-linear}--\eqref{eq:reduced-parameter-constant} using the pseudoinverse constructions $N^\star$ and $\Lambda^\star$, since no alternative multipliers can satisfy these conditions if the pseudoinverse constructions fail.


\end{remark}

\subsection{Comparison with AH-Polytope Containment Conditions
}
\label{subsec:ah-comparison}



The preceding subsections derive containment conditions directly from CZ representations. 
As discussed in Section~\ref{sec:intro}, an alternative approach is to convert CZs into AH-polytopes and apply the LP-based sufficient conditions for AH-polytope containment in~\cite{sadraddini2019linear}. We compare the two approaches in terms of exactness and conservatism using two common CZ-to-AH-polytope conversions. In particular, by exploiting the affine hull of the factor set $\Xi_x$, the proposed conditions can certify containment in cases where the AH-polytope-based conditions fail under both conversions.



An AH-polytope is an affine image $\mathcal Z=\bar z+Z\mathcal P$ of an H-polytope $\mathcal P=\{x\in\mathbb R^n\mid Hx\leq h\}$, where $\ker(H)=\{0\}$ \cite[Definition~2]{sadraddini2019linear}. This representation can compactly encode zonotopes, projections of H-polytopes, and Minkowski sums of H-polytopes without explicit vertex or facet enumeration. The LP-based sufficient conditions for AH-polytope containment established in~\cite{sadraddini2019linear} are given in the following lemma.

\begin{lemma}[{\cite[Theorem 1]{sadraddini2019linear}}]\label{lem:AH-containment}
Let $\mathcal X = \bar x + X\mathcal P_x$ and $\mathcal Y = \bar y + Y\mathcal P_y$ be two AH-polytopes, where $\mathcal P_x = \{z \mid H_x z \leq h_x\}$ is full-dimensional and $\mathcal P_y = \{z \mid H_y z \leq h_y\}$. Then $\mathcal X \subseteq \mathcal Y$ if there exist $\Gamma$, $\gamma$, and $\Lambda \geq 0$ satisfying
\begingroup
\setlength{\abovedisplayskip}{3pt}  
\setlength{\belowdisplayskip}{3pt}
\begin{equation} \label{eq:linear-encode-ah}
\begin{aligned}
&X = Y \Gamma, \quad \bar y -\bar x = Y \gamma, \\
& \Lambda H_x = H_y \Gamma, \quad \Lambda h_x \leq h_y + H_y \gamma.
\end{aligned}
\end{equation}
\endgroup
\end{lemma}

We compare the proposed CZ containment conditions with the AH-polytope containment conditions \eqref{eq:linear-encode-ah} in terms of exactness and conservatism. Regarding exactness, \cite[Corollary 1]{sadraddini2019linear} establishes that the AH-polytope containment conditions~\eqref{eq:linear-encode-ah} are also necessary if
\begingroup
\setlength{\abovedisplayskip}{3pt}  
\setlength{\belowdisplayskip}{3pt}
\begin{equation}   \operatorname{range}\!\left((H_y^\top)^\dagger Y^\top\right)
    \oplus\ker(H_y^\top)=\mathbb{R}^{r_y},
    \label{eq:ah-original-condition}
\end{equation}
\endgroup
where $r_y$ denotes the number of rows of $H_y$. 

The following result provides simpler equivalent characterizations of  \eqref{eq:ah-original-condition}. The proof is provided in Appendix~\ref{app:proof-aheq}.


\begin{proposition}
\label{prop:ah-equivalent-condition}
Condition \eqref{eq:ah-original-condition} is equivalent to
\begingroup
\setlength{\abovedisplayskip}{3pt}  
\setlength{\belowdisplayskip}{3pt}
\begin{equation}
    \ker(Y)\cap\operatorname{range}(H_y^\top)=\{0\},
    \label{eq:ah-parameter-condition}
\end{equation}
\endgroup
or, equivalently,
\begingroup
\setlength{\abovedisplayskip}{3pt}  
\setlength{\belowdisplayskip}{3pt}
\begin{equation}
    \ker(Y)\cap\ker(H_y)^\perp=\{0\}.
    \label{eq:ah-injectivity-effective-directions}
\end{equation}
\endgroup
\end{proposition}

Condition~\eqref{eq:ah-injectivity-effective-directions} requires $Y$ to be injective on $\ker(H_y)^\perp$. Since the underlying H-polytope $\mathcal P_y$ is assumed to be bounded, $H_y$ has full column rank, implying $\ker(H_y)=\{0\}$. Thus, \eqref{eq:ah-injectivity-effective-directions} reduces to $\ker(Y)=\{0\}$, i.e., $Y$ has full column rank.

Regarding conservatism, a major source is the full-dimensionality assumption on $\mathcal P_x$ in Lemma~\ref{lem:AH-containment}. Although the conditions~\eqref{eq:linear-encode-ah} remain sufficient for lower-dimensional  $\mathcal P_x$, they may be more conservative in this case.

Based on Proposition~\ref{prop:ah-equivalent-condition} and the full-dimensionality assumption, we compare the proposed CZ containment conditions with the AH-polytope containment conditions under two common CZ-to-AH-polytope conversions: \emph{Direct Conversion (DC)} and \emph{Null-Space Parameterization (NSP)}. We use the subscripts $x$ and $y$ to distinguish the matrices and vectors in the AH-polytope representations of $\mathcal X$ and $\mathcal Y$, respectively.



\subsubsection{Direct Conversion}
The DC method described in \cite{yang2022efficient} replaces the equality constraints of $\mm X$ with pairs of inequalities, yielding the AH-polytope representation $\mm X=\bar x^{DC}+X^{DC}\mathcal P_x^{DC}$, where $\mathcal P_x^{DC}=\{\xi_x\mid H_x^{DC}\xi_x\leq h_x^{DC}\}=\Xi_x$, 
\begingroup
\setlength{\abovedisplayskip}{3pt}  
\setlength{\belowdisplayskip}{3pt}
\begin{equation}\label{eq:AH-DC}
\begin{aligned}
&\bar x^{DC}=c_x,\quad X^{DC}=G_x,\\
&H_x^{DC}=\mat{I_{m_x}\\-I_{m_x}\\A_x\\-A_x},\quad h_x^{DC}=\mat{\mt{1}_{m_x}\\\mt{1}_{m_x}\\b_x\\-b_x}.
\end{aligned}
\end{equation}
\endgroup
For any CZ $\mm Y$, its DC representation satisfies $\ker(H_y^{DC})=\{0\}$ and hence $\ker(H_y^{DC})^\perp=\mathbb R^{m_y}$. Consequently, condition~\eqref{eq:ah-injectivity-effective-directions} reduces to $\ker(G_y)=\{0\}$, which is more restrictive than \eqref{eq:equality-locking}.



Moreover, applying the AH-polytope containment conditions~\eqref{eq:linear-encode-ah} under DC may introduce additional conservatism because $\mathcal P_x^{DC}$ is generally not full-dimensional. Specifically, if $\Xi_x$ is nonempty and $\operatorname{rank}(A_x)>0$, then $\mathcal P_x^{DC}=\Xi_x$ lies in the proper affine subspace $\{\xi_x\in\mathbb R^{m_x}\mid A_x\xi_x=b_x\}$ and is therefore not full-dimensional in $\mathbb R^{m_x}$. In contrast, Theorem~\ref{thm:cz-containment-sufficient} does not require $\Xi_x$ to be full-dimensional, as its affine-hull structure is explicitly captured by the equality constraints and multipliers in \eqref{eq:thm1}--\eqref{eq:thm2}. 

The following example demonstrates that the proposed conditions in Theorem \ref{thm:cz-containment-sufficient} can certify containment even when the AH-polytope-based conditions under DC fail. 


\begin{example}
\label{ex:cz-vs-direct-ah}
Consider two CZs 
$
    \mathcal{X}
    =\left\langle
      \begin{bmatrix}1&0\\0&1\end{bmatrix},
      \begin{bmatrix}0\\0\end{bmatrix},
      \begin{bmatrix}1&-1\end{bmatrix},
      0
    \right\rangle
$
and
$
    \mathcal{Y}
    =\left\langle
      \begin{bmatrix}1\\1\end{bmatrix},
      \begin{bmatrix}0\\0\end{bmatrix},\emptyset,\emptyset
    \right\rangle.
$
Since $(\xi_{x})_1=(\xi_{x})_2$, we have
$\mathcal{X}=\{[t,t]^\top\mid |t|\leq1\}=\mathcal{Y}$. However, 
a direct employment of Lemma~\ref{lem:AH-containment} 
requires $G_x=G_y\Gamma$, i.e.,
$\mat{1 & 0 \\ 0 & 1}=\begin{bmatrix}1\\1\end{bmatrix}
\begin{bmatrix}\gamma_1&\gamma_2\end{bmatrix}$, 
which is impossible. In contrast, the conditions~\eqref{eq:LP_origin} in Theorem~\ref{thm:cz-containment-sufficient} are satisfied by, for example, $T=[1,0]$, $d = 0$, 
$N= \mat{0 \\ -1}
$, $U = \mat{1 & 0 \\ 0 & 0}$, $V = \mat{0 & 0 \\ 1& 0}$, and $W =\mat{0 \\ 0}$, thereby certifying $\mathcal X \subseteq \mathcal Y$.
\end{example}

\subsubsection{Null-Space Parameterization Conversion} \label{sec:relax_assumpt}

The NSP conversion described in~\cite{raghuraman2022set} reparameterizes the CZ factor space using a basis of $\ker(A_x)$. Specifically, let $s_x$ be a particular solution to $A_xs_x=b_x$, and let the columns of $K_x\in\mathbb R^{m_x\times(m_x-\operatorname{rank}(A_x))}$ form a basis of $\ker(A_x)$. Then, every $\xi_x$ satisfying $A_x\xi_x=b_x$ can be expressed as $\xi_x=s_x+K_xz_x$, where $z_x\in\mathbb R^{m_x-\operatorname{rank}(A_x)}$. This yields an AH-polytope representation $\mathcal X=\bar x^{NSP}+X^{NSP}\mathcal P_x^{NSP}$, where $\mathcal P_x^{NSP}=\{z_x\mid H_x^{NSP}z_x\leq h_x^{NSP}\}$ and
\begingroup
\setlength{\abovedisplayskip}{3pt}  
\setlength{\belowdisplayskip}{3pt}
\begin{equation} \label{eq:AH-NSP}
    \begin{aligned}
&\bar x^{NSP} = c_x + G_x s_x, \ X^{NSP} = G_x K_x, \\ 
& H_{x}^{NSP} = \mat{K_x \\ -K_x}, \ h_x^{NSP} = \mat{\mathbf{1} - s_x \\ \mathbf{1}+s_x}. 
\end{aligned}
\end{equation}
\endgroup

Under the NSP conversion, condition~\eqref{eq:ah-injectivity-effective-directions} is equivalent to \eqref{eq:equality-locking} with the relations in \eqref{eq:AH-NSP}. Specifically, since the columns of $K_y$ form a basis of $\ker(A_y)$ and $K_y$ has full column rank, we have  $\ker(H_y^{NSP})=\{0\}$, and thus
\begingroup
\setlength{\abovedisplayskip}{3pt}  
\setlength{\belowdisplayskip}{3pt}
\[
\ker(Y^{NSP})\cap\ker(H_y^{NSP})^\perp=\{0\}
\!\iff\! \ker(G_yK_y)=\{0\}.
\]
\endgroup
Furthermore, since $\operatorname{range}(K_y)=\ker(A_y)$,
\begingroup
\setlength{\abovedisplayskip}{3pt}  
\setlength{\belowdisplayskip}{3pt}
\[
\ker(G_yK_y)=\{0\}
\!\iff\! \ker(G_y)\cap\ker(A_y)=\{0\}.
\]
\endgroup

Moreover, Assumption~\ref{assump:affine-hull-condition} ensures that $\mathcal P_x^{NSP}$ is full-dimensional in the reduced coordinate space. Under this assumption, the proposed conditions~\eqref{eq:LP_origin} in Theorem~\ref{thm:cz-containment-sufficient} are equivalent to the AH-polytope containment conditions~\eqref{eq:linear-encode-ah} under the NSP conversion. Specifically, substituting \eqref{eq:AH-NSP} into \eqref{eq:linear-encode-ah} yields
\begingroup
\setlength{\abovedisplayskip}{3pt}  
\setlength{\belowdisplayskip}{3pt}
\begin{subequations}
\label{eq:NSP-containment-certificate}
\begin{align}
G_xK_x &= G_yK_y\Gamma, \label{eq:NSP-containment-certificate1}\\
c_x+G_xs_x &= c_y+G_ys_y-G_yK_y\gamma, \label{eq:NSP-containment-certificate2}\\
L H_x^{NSP} &= H_y^{NSP}\Gamma, \label{eq:NSP-containment-certificate3}\\
L h_x^{NSP} &\leq h_y^{NSP}+H_y^{NSP}\gamma,
\quad L\geq0, \label{eq:NSP-containment-certificate4}
\end{align}
\end{subequations}
\endgroup
where $L$ denotes the nonnegative multiplier in \eqref{eq:linear-encode-ah}, distinguishing it from $\Lambda$ in \eqref{eq:thm3}--\eqref{eq:thm4}.


To establish the equivalence, first suppose that
\eqref{eq:thm1}--\eqref{eq:thm6} hold.
Since $A_xK_x=0$, \eqref{eq:thm3} implies
$A_yTK_x=0$. Moreover,
\eqref{eq:thm3}--\eqref{eq:thm4} yield
$A_y(Ts_x+d)=b_y$.
Because the columns of $K_y$ form a basis of
$\ker(A_y)$, there exist $\Gamma$ and $\gamma$ such that
\begingroup
\setlength{\abovedisplayskip}{3pt}  
\setlength{\belowdisplayskip}{3pt}
\begin{align*}
TK_x=K_y\Gamma,
    \qquad Ts_x+d=s_y-K_y\gamma.   
\end{align*}
\endgroup
Multiplying \eqref{eq:thm1} by $K_x$ yields \eqref{eq:NSP-containment-certificate1}, while evaluating \eqref{eq:thm1}--\eqref{eq:thm2} at $s_x$
yields \eqref{eq:NSP-containment-certificate2}. Furthermore, for every
$\xi_x=s_x+K_xz_x\in\Xi_x$, we have
\begingroup
\setlength{\abovedisplayskip}{3pt}  
\setlength{\belowdisplayskip}{3pt}
\begin{align*}
    T\xi_x+d=s_y+K_y(\Gamma z_x-\gamma).
\end{align*}
\endgroup
Thus, the feasibility of $T\xi_x+d$ in $\Xi_y$ implies
$\Gamma\mathcal P_x^{NSP}-\gamma
\subseteq\mathcal P_y^{NSP}$. 
By LP duality, this inclusion admits a nonnegative
multiplier $L$ satisfying \eqref{eq:NSP-containment-certificate3}--\eqref{eq:NSP-containment-certificate4}. 
Conversely, suppose that \eqref{eq:NSP-containment-certificate} holds. Since $K_x$ has full column rank, there exists $T$ satisfying $TK_x=K_y\Gamma$. Set $d=s_y-K_y\gamma-Ts_x$. By \eqref{eq:NSP-containment-certificate1}, $(G_x-G_yT)K_x=0$;  similarly, $A_yTK_x=0$. Consequently, there exist $N$ and $\Lambda$ satisfying \eqref{eq:thm1} and \eqref{eq:thm3}. Furthermore, \eqref{eq:NSP-containment-certificate2} and the definition of $d$ imply \eqref{eq:thm2} and \eqref{eq:thm4}. Finally, \eqref{eq:NSP-containment-certificate3}--\eqref{eq:NSP-containment-certificate4} ensure $\|T\xi_x+d\|_\infty\leq1$ for all $\xi_x\in\Xi_x$, which, by LP duality, is equivalent to \eqref{eq:thm5}--\eqref{eq:thm6}. 
Therefore, under Assumption~\ref{assump:affine-hull-condition}, the two formulations are equivalent and certify the same affine mappings $\xi_y=T\xi_x+d$ on $\Xi_x$.

When Assumption~\ref{assump:affine-hull-condition} does not hold, however, the NSP-based containment condition can be more conservative. In this case, the box constraints $\|\xi_x\|_\infty\leq 1$ imply additional affine equalities, so that
\begingroup
\setlength{\abovedisplayskip}{2pt}
\setlength{\belowdisplayskip}{3pt}
\begin{equation}
\label{eq:NSP-strict-affine-hull}
    \operatorname{aff}(\Xi_x)
    \subsetneq \{\xi_x\mid A_x\xi_x=b_x\}.
\end{equation}
\endgroup
The NSP mapping $z_x\mapsto s_x+K_xz_x$ is an affine bijection from $\mathbb R^{m_x-\operatorname{rank}(A_x)}$ onto the solution space of $A_x\xi_x=b_x$ and maps $\mathcal P_x^{NSP}$ onto $\Xi_x$. Thus, \eqref{eq:NSP-strict-affine-hull} implies that $\mathcal P_x^{NSP}$ is lower-dimensional in the NSP coordinates. Hence, condition~\eqref{eq:NSP-containment-certificate1} may introduce conservatism, as it must hold along all directions in $\ker(A_x)$, including those outside the direction space of $\operatorname{aff}(\Xi_x)$.

In contrast, the proposed CZ containment conditions can be extended to this case by incorporating the complete affine-hull description without Assumption~\ref{assump:affine-hull-condition}. Specifically, write
\begingroup
\setlength{\abovedisplayskip}{3pt}  
\setlength{\belowdisplayskip}{3pt}
\[
    \operatorname{aff}(\Xi_x)=\{\xi_x\mid E_x\xi_x=f_x\},
\]
\endgroup
where $E_x=[A_x;H_{\mathcal W_x}]$ and $f_x=[b_x;\mathbf{1}_{|\mathcal W_x|}]$, with $H_{\mathcal W_x}$ consisting of the rows of $H_{\Xi_x}$ indexed by $\mathcal W_x$ defined in \eqref{eq:affine-hull-xi-characterization}. 
As established in the proof of Lemma~\ref{lem:affine-identity}, an affine identity holds on $\Xi_x$ if and only if it holds on
its affine hull, i.e., 
\begingroup
\setlength{\abovedisplayskip}{3pt}  
\setlength{\belowdisplayskip}{3pt}
\begin{equation*}
    Fz+g=0,\ \forall z\in\Xi_x
    \iff
    Fz+g=0,\ \forall z\in\operatorname{aff}(\Xi_x).
\end{equation*}
\endgroup
Thus, Lemma~\ref{lem:affine-identity} remains valid with $(A_x,b_x)$ replaced by $(E_x,f_x)$, and conditions~\eqref{eq:thm1}--\eqref{eq:thm4} generalize to
\begingroup
\setlength{\abovedisplayskip}{3pt}  
\setlength{\belowdisplayskip}{3pt}
\begin{subequations}
\label{eq:general-affine-hull-matching}
\begin{align}
    G_x &= G_yT+NE_x,\\
    c_x &= c_y+G_yd-Nf_x,\\
    A_yT &= \Lambda E_x,\\
    b_y-A_yd &= \Lambda f_x,
\end{align}
\end{subequations}
\endgroup
where the dimensions of $N$ and $\Lambda$ are adjusted accordingly. The box feasibility conditions~\eqref{eq:thm5}--\eqref{eq:thm6} remain unchanged, as they follow from LP duality over the original factor set $\Xi_x$. Consequently, \eqref{eq:general-affine-hull-matching} together with \eqref{eq:thm5}--\eqref{eq:thm6} extends Theorem~\ref{thm:cz-containment-sufficient} without Assumption~\ref{assump:affine-hull-condition}.

The following example demonstrates that the generalized CZ containment conditions \eqref{eq:general-affine-hull-matching} can be strictly less conservative than the AH-polytope containment conditions under the NSP conversion.


\begin{example}
\label{ex:cz-vs-NSP-ah}
Consider the CZ 
$\mathcal X=\langle G_x,c_x,A_x,b_x\rangle$, where $G_x=\begin{bmatrix}1&0&0\\0&0&1\end{bmatrix}$, 
$c_x=\mat{0 \\ 0}$, $A_x=[1,1,0]$, 
$b_x=2$, 
and the CZ 
$\mathcal Y=\langle G_y,c_y,\emptyset,\emptyset\rangle$, 
with $G_y\!=\!\mat{0 \\ 1}$ and $c_y\!=\!\mat{1 \\ 0}$.
The equality constraint $(\xi_{x})_1+(\xi_{x})_2=2$ and the box constraints 
imply $(\xi_{x})_1=(\xi_{x})_2=1$.
Thus,
$\Xi_x=\{[1,1,t]^\top\mid |t|\leq1\}$ and
$\mathcal X=\mathcal Y$. Under the NSP conversion, choose
$s_x\!=\!\mat{1 \\ 1 \\ 0}$, $K_x\!=\!\begin{bmatrix}1&0\\-1&0\\0&1\end{bmatrix}$, and $s_y\!=\!0$, $K_y\!=\!1$.
The resulting $\mathcal P_x^{NSP}=\{[0,t]^\top\mid |t|\leq1\}$ is not full-dimensional in $\mathbb R^2$.
Moreover, $G_xK_x=I_2$, whereas $\operatorname{rank}(G_yK_y)=1$, so no $\Gamma$ can satisfy \eqref{eq:NSP-containment-certificate1}. This failure arises because the first column of $K_x$, $\mat{1 \\ -1 \\ 0}$, belongs to $\ker(A_x)$ but not to the direction space of $\operatorname{aff}(\Xi_x)$.


In contrast, the generalized CZ containment conditions~\eqref{eq:general-affine-hull-matching} account for the complete affine hull $\operatorname{aff}(\Xi_x)=\{\xi_x\mid E_x\xi_x=f_x\}$, where
$E_x=\begin{bmatrix}1&0&0\\0&1&0\end{bmatrix},
f_x=\mat{1 \\ 1}$. 
Choosing $T=[0,0,1],d=0,N=\begin{bmatrix}1&0\\0&0\end{bmatrix},U=\mat{0&0&1\\0&0&0},V=\mat{0&0&0\\0&0&1}$ and $W=\mat{0 \\ 0}$  satisfies $G_x-G_yT=NE_x$ and $c_x-c_y-G_yd=-Nf_x$. Since $\mathcal Y$ has no equality constraints and $\xi_y=T\xi_x+d=(\xi_{x})_3$ satisfies $|\xi_y|\leq1$ for all $\xi_x\in\Xi_x$, the generalized conditions \eqref{eq:general-affine-hull-matching} certify $\mathcal X\subseteq\mathcal Y$.
\end{example}

Beyond the theoretical comparisons, the proposed CZ containment conditions offer a computational advantage by preserving the sparsity of the original CZ representations. In contrast, NSP may produce denser matrices through null-space parameterization, potentially increasing the computational cost of the resulting LPs. This advantage is demonstrated numerically in 
Example~\ref{ex:nncs-forward-invariance} of Section \ref{sec:verify_FI}.


\section{Convex Hull of Hybrid Zonotopes via Lift-and-Project 
}
\label{sec:hz-exact-hull}



This section develops a lift-and-project construction of a hierarchy of CZ overapproximations of the convex hull of an HZ with $m\geq1$ continuous factors and $n_b\geq1$ binary factors. Starting from the continuous relaxation of all binary factors, the hierarchy progressively enforces binary restrictions in a fixed order. At level $k$, the approximation is obtained by taking the convex hull of the set in which the first $k$ transformed binary factors are restricted to $\{0,1\}$. The hierarchy becomes exact at $k=n_b$.


\begin{figure}[!t]
    \centering
    \includegraphics[width=0.85\linewidth]{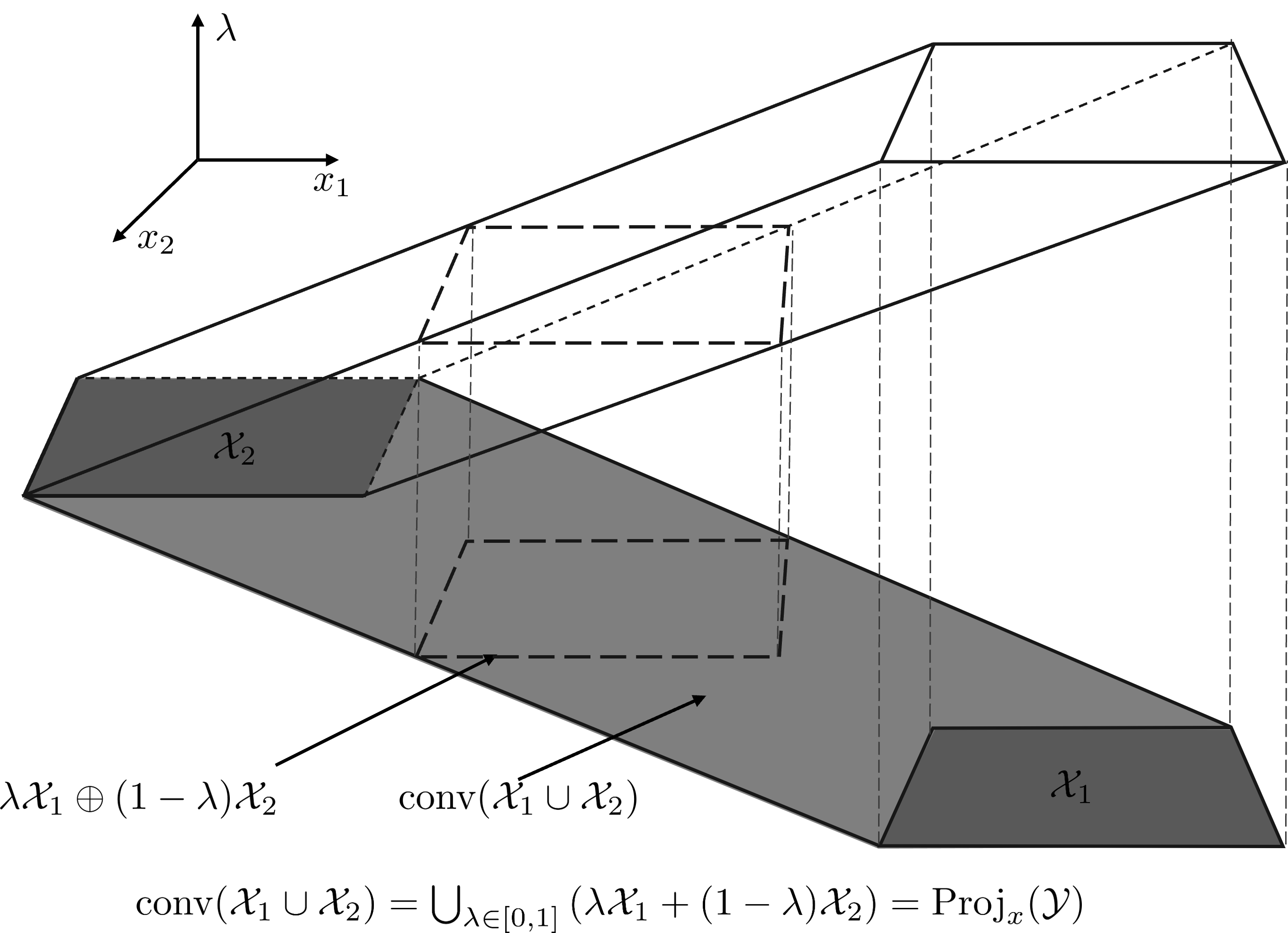}
\caption{Illustration of the lift-and-project construction for the convex hull of an HZ $\mm H = \mm X_1 \cup \mm X_2$. 
The parameter $\lambda\in[0,1]$ defines weighted Minkowski sums of $\mathcal X_1$ and $\mathcal X_2$, while projecting the lifted set $\mathcal Y$ onto the original state space yields their exact convex hull.}
    \label{fig:lift-and-project}
\end{figure}

The basic idea of the proposed lift-and-project construction is illustrated in Fig.~\ref{fig:lift-and-project}. Consider an HZ represented as the union of two CZs, $\mathcal H=\mathcal X_1\cup\mathcal X_2$. Introducing a scalar $\lambda\in[0,1]$ and lifted variables $x^{(1)}$ and $x^{(2)}$, we construct a set $\mathcal Y$ in the extended $[x;x^{(1)};x^{(2)};\lambda]$-space such that
\begingroup
\setlength{\abovedisplayskip}{3pt}  
\setlength{\belowdisplayskip}{3pt}
\[
\operatorname{proj}_{x}\bigl(\mathcal Y\cap\{\lambda=r\}\bigr)=r\mathcal X_1+(1-r)\mathcal X_2
\]
\endgroup
for every $r\in[0,1]$. Thus, varying $r$ over $[0,1]$ generates all convex combinations of points in the two CZs, yielding
\begingroup
\setlength{\abovedisplayskip}{3pt}  
\setlength{\belowdisplayskip}{3pt}
\[
\operatorname{proj}_{x}(\mathcal Y)=\bigcup_{r\in[0,1]}\left(r\mathcal X_1+(1-r)\mathcal X_2\right)=\operatorname{conv}(\mathcal X_1\cup\mathcal X_2).
\]
\endgroup


This construction can be extended to a general nonempty HZ $\mathcal H=\hz{}$ with $m\geq1$ continuous factors and $n_b\geq1$ binary factors. First, we introduce $\beta=(\xi^b+\mathbf1_{n_b})/2$ to transform the binary factors from $\{-1,1\}$ to $\{0,1\}$, and define
\begingroup
\setlength{\abovedisplayskip}{3pt}  
\setlength{\belowdisplayskip}{3pt}
\begin{align*}
\widetilde c=c-G^b\mathbf1_{n_b},\;
\widetilde G^b=2G^b,\;
\widetilde b=b+A^b\mathbf1_{n_b},\;
\widetilde A^b=2A^b.
\end{align*}
\endgroup
Let $n_f=m+n_b$ denote the dimension of the full factor space, and define $z=[(\xi^c)^\top,\beta^\top]^\top\in\mathbb R^{n_f}$, $G=[G^c,\widetilde G^b]$, and $F=[A^c,\widetilde A^b]$. The corresponding factor set is
\begingroup
\setlength{\abovedisplayskip}{3pt}  
\setlength{\belowdisplayskip}{3pt}
\[
\mathcal B =\left\{z=\begin{bmatrix}\xi^c\\\beta\end{bmatrix} \in \mathbb R^{n_f}\;\middle|\;
\begin{aligned}
&Fz=\widetilde b,\\
&\|\xi^c\|_\infty\leq1,\\
&\beta\in\{0,1\}^{n_b}
\end{aligned}\right\}.
\]
\endgroup
Then, 
\begingroup
\setlength{\abovedisplayskip}{3pt}
\begin{align*}
\mathcal H=\widetilde c+G\mathcal B.    
\end{align*}
\endgroup
By the affine invariance of convex hull,
\begingroup
\setlength{\abovedisplayskip}{3pt}  
\setlength{\belowdisplayskip}{3pt}
\begin{align*}
  \operatorname{conv}(\mathcal H)=\widetilde c+G\operatorname{conv}(\mathcal B).  
\end{align*}
\endgroup

We define the continuous relaxation of $\mathcal B$ as
\begingroup
\setlength{\abovedisplayskip}{3pt}  
\setlength{\belowdisplayskip}{3pt}
\begin{equation} \label{eq:R0}
    \mathcal R_0=\left\{z=\begin{bmatrix}\xi^c\\\beta\end{bmatrix}
\;\middle|\;
\begin{aligned}
&Fz=\widetilde b,\\
&-\mathbf1_{m}\leq\xi^c\leq\mathbf1_{m},\\
&0\leq\beta\leq\mathbf1_{n_b}
\end{aligned}\right\},
\end{equation}
\endgroup
and fix an ordering $(j_1,\ldots,j_{n_b})$ of the binary factors. For $k\in[n_b]$, define the index sets $J_k=\{j_1,\ldots,j_k\},
\bar J_k=\{1,\ldots,n_b\}\setminus J_k=\{\bar j_1,\ldots,\bar j_{n_b-k}\}$, 
and the corresponding ordered subvectors $\beta_{J_k}=[\beta_{j_1};\cdots;\beta_{j_k}]$ and $\beta_{\bar J_k}=[\beta_{\bar j_1};\cdots;\beta_{\bar j_{n_b-k}}]$. 
For each $k\in\{1,\ldots,n_b\}$, define
\begingroup
\setlength{\abovedisplayskip}{3pt}  
\setlength{\belowdisplayskip}{3pt}
\begin{equation}
\label{eq:Rk}
\mathcal R_k=\operatorname{conv}(\mathcal S_k),
\end{equation}
\endgroup
where $\mathcal S_k=\{z\in\mathcal R_0\mid\beta_{J_k}\in\{0,1\}^k\}$. Thus, $\mathcal S_k$ retains the binary restrictions on the first $k$ factors while relaxing the remaining $n_b-k$ factors to $[0,1]$. 
Since $\mathcal S_1\subseteq\mathcal R_0$, $\mathcal S_{k+1}\subseteq\mathcal S_k$ for $k=1,\ldots,n_b-1$, and $\mathcal S_{n_b}=\mathcal B$, the sets $\mathcal R_k$ satisfy
\begingroup
\setlength{\abovedisplayskip}{3pt}  
\setlength{\belowdisplayskip}{3pt}
\begin{equation}
\mathcal R_0\supseteq\mathcal R_1\supseteq\cdots\supseteq\mathcal R_{n_b}=\operatorname{conv}(\mathcal B).
\end{equation}
\endgroup
Define 
\begingroup
\setlength{\abovedisplayskip}{3pt}  
\setlength{\belowdisplayskip}{3pt}
\begin{align*}
\overline{\mathcal H}_k=\widetilde c+G\mathcal R_k,\ k=0,\ldots,n_b.
\end{align*}
\endgroup
Then, 
\begingroup
\setlength{\abovedisplayskip}{3pt}  
\setlength{\belowdisplayskip}{3pt}
\begin{equation}\label{eqHk}
\operatorname{conv}(\mathcal H)=\overline{\mathcal H}_{n_b}\subseteq\overline{\mathcal H}_{n_b-1}\subseteq\cdots\subseteq\overline{\mathcal H}_0.
\end{equation}
\endgroup
Thus, $\overline{\mathcal H}_k$ forms a hierarchy of monotonically tightening overapproximations of $\operatorname{conv}(\mathcal H)$, becoming exact at $k=n_b$.


To construct $\mathcal R_k$, let $y=[\xi^c;\beta_{\bar J_k}]\in\mathbb R^{r_k}$, where $r_k=m+n_b-k$, collect the factor coordinates not subject to the retained binary restrictions. Let $E_k\in\mathbb R^{n_f\times r_k}$ and $H_k\in\mathbb R^{n_f\times k}$ be the corresponding coordinate-embedding matrices satisfying $E_k^\top z=y,H_k^\top z=\beta_{J_k}$. Equivalently, $[E_k,H_k]^\top$ is the permutation matrix that reorders $z$ as $[\xi^c;\beta_{\bar J_k};\beta_{J_k}]$, yielding $z=E_ky+H_k\beta_{J_k}$. Define $F_k^y=FE_k$ and $F_k^J=FH_k$. The equality constraints become
$Fz=F_k^yy+F_k^J\beta_{J_k}=\widetilde b$. By construction, the embedding matrices satisfy
\begingroup
\setlength{\abovedisplayskip}{3pt}  
\setlength{\belowdisplayskip}{3pt}
\begin{equation}
    \label{eq:fs-embedding-identities}
    \begin{aligned}
    E_k^\top E_k&=I_{r_k},\quad H_k^\top H_k=I_k,\\
    E_k^\top H_k&=0,\quad
    E_kE_k^\top+H_kH_k^\top=I_{n_f}.
    \end{aligned}
\end{equation}
\endgroup

Define $d_k=[0_m;\tfrac12\mathbf1_{n_b-k}]$ and $T_k=\mat{I_m & 0 \\ 0 & \tfrac12I_{n_b-k}}$. 
The box constraints on $y$ can then be equivalently expressed as $y=d_k+T_k\alpha$, where $\|\alpha\|_\infty\leq1$.
Let $\Sigma_k=\{0,1\}^k$ denote the set of all assignments to the retained binary coordinates $\beta_{J_k}$. For each $\sigma\in\Sigma_k$, fix $\beta_{J_k}=\sigma$ and define
\begingroup
\setlength{\abovedisplayskip}{3pt}  
\setlength{\belowdisplayskip}{3pt}
\begin{align}
a_k(\sigma)&=F_k^yd_k-\widetilde b+F_k^J\sigma, \label{eq:aksigma}\\
\mathcal Z_{k,\sigma}&=\left\{E_ky+H_k\sigma\;\middle|\;\begin{aligned}&F_k^yT_k\alpha+a_k(\sigma)=0,\\&y=d_k+T_k\alpha,\\&\|\alpha\|_\infty\leq1\end{aligned}\right\}. \label{eq:factor-space-leaf}
\end{align}
\endgroup

Lemma \ref{lem:identity_leaf_decomposition} provides a decomposition of $\mathcal R_k$ in terms of sets $\mathcal Z_{k,\sigma}$. Its proof is provided in Appendix~\ref{app:proof-lem-identity-leaf}.


\begin{lemma}
\label{lem:identity_leaf_decomposition}
The set $\mathcal R_k$ defined in \eqref{eq:Rk} satisfies
\begingroup
\setlength{\abovedisplayskip}{3pt}  
\setlength{\belowdisplayskip}{3pt}
\begin{equation}
\label{eq:identity_leaf_decomposition}
\mathcal R_k=\conv\left(\bigcup_{\sigma\in\Sigma_k}\mathcal Z_{k,\sigma}\right).
\end{equation}
\endgroup
\end{lemma}


Lemma~\ref{lem:bounded_disjunctive_hull} adapts the disjunctive formulation of~\cite[Theorem~4]{cornuejols2008valid} to obtain an exact lift-and-project representation of the convex hull of a finite union of bounded H-represented polytopes. This result enables the computation of $\operatorname{conv}(\cup_{\sigma\in\Sigma_k}\mathcal Z_{k,\sigma})$ in \eqref{eq:identity_leaf_decomposition}.




\begin{lemma}
\label{lem:bounded_disjunctive_hull}
Given $\mathcal Z_i
=\{w\in\R^{n_f}\mid D_i w\leq h_i\}$, $i\in[N]$, suppose that at least one $\mathcal Z_i$ is nonempty and
\begingroup
\setlength{\abovedisplayskip}{3pt}  
\setlength{\belowdisplayskip}{3pt}
\begin{equation}
\label{eq:lemma_zero_homogeneous_cones}
\{r\in\R^{n_f}\mid D_i r\leq0\}=\{0\},
\qquad i\in[N].
\end{equation}
\endgroup
Introduce $\lambda_i\in\R_{\geq 0}$ and $v_i\in\R^{n_f}$. Define $\mathcal Y^{\text{disj}}$ as the set of tuples
$(\{v_i,\lambda_i\}_{i=1}^{N},z)$ satisfying $D_i v_i\leq h_i\lambda_i$ and $z=\sum_{i=1}^{N}v_i$ with $\lambda_i\geq0$, 
$\sum_{i=1}^{N}\lambda_i=1$, $i\in[N]$. 
Then,  
$\operatorname{proj}_z(\mathcal Y^{\text{disj}}) =\conv\left(\bigcup_{i=1}^{N}\mathcal Z_i\right)$.

\end{lemma}



Fix an enumeration $\sigma^{(1)},\ldots,\sigma^{(2^k)}$ of $\Sigma_k$, and let $a_k^{(i)}:=a_k(\sigma^{(i)})$, $i\in[2^k]$, where $a_k(\cdot)$ is defined in \eqref{eq:aksigma}. The following proposition provides an exact lift-and-project computation of $\mathcal R_k$. The proof is provided in Appendix~\ref{app:proof-prop-balas}.



\begin{proposition}
\label{prop:identity_balas_leaf_hull}
Introduce $\lambda_i\in\R_{\geq 0}$, $\eta_i\in\R^{r_k}$, $v_i\in\R^{n_f}$, and $z\in\R^{n_f}$. Define $\mathcal Y_k^{\mathrm{LaP}}$ as the lifted set of tuples $(\{v_i,\eta_i,\lambda_i\}_{i=1}^{2^k},z)$ satisfying
\begingroup
\setlength{\abovedisplayskip}{3pt}  
\setlength{\belowdisplayskip}{3pt}
\begin{equation}
\label{eq:identity_extended_polyhedron}
\begin{aligned}
&z=\sum_{i=1}^{2^k}v_i,
\;\sum_{i=1}^{2^k}\lambda_i=1,\;\lambda_i\geq0,\;i\in[2^k].\\
&v_i=E_k(d_k\lambda_i+T_k\eta_i)
+H_k\sigma^{(i)}\lambda_i,\\
&F_k^yT_k\eta_i+a_k^{(i)}\lambda_i=0,\\
&-\lambda_i\mathbf1_{r_k}\leq\eta_i
\leq\lambda_i\mathbf1_{r_k}.
\end{aligned}
\end{equation}
\endgroup
Then,  
\begingroup
\setlength{\abovedisplayskip}{3pt}  
\setlength{\belowdisplayskip}{3pt}
\begin{align*}
\operatorname{proj}_z(\mathcal Y_k^{\mathrm{LaP}})
=
\operatorname{conv}
\left(
\bigcup_{i=1}^{2^k}
\mathcal Z_{k,\sigma^{(i)}}
\right)
=
\mathcal R_k.    
\end{align*}
\endgroup

\end{proposition}

Proposition~\ref{prop:identity_balas_leaf_hull} applies Lemma~\ref{lem:bounded_disjunctive_hull} to the at most $2^k$ nonempty leaf polytopes comprising $\mathcal S_k$. By introducing $\eta_i=\lambda_i\alpha_i$, where $\alpha_i$ is the factor vector in the CZ representation of $\mathcal Z_{k,\sigma^{(i)}}$ and $\lambda_i$ is the corresponding convex combination weight, the formulation recovers the disjunctive representation of Lemma~\ref{lem:bounded_disjunctive_hull} upon eliminating $\eta_i$.

The following theorem provides an explicit CZ representation of $\mathcal R_k$. The proof is given in Appendix~\ref{app:proof-thm4}.



\begin{theorem}    \label{thm:identity_factor_one_shot_CZ}
    Let \(k\in [n_b]\) and suppose that
\(r_k=m+n_b-k\geq2\). The set $\mathcal R_k$ in \eqref{eq:identity_leaf_decomposition} has the exact CZ representation
\begingroup
\setlength{\abovedisplayskip}{3pt}  
\setlength{\belowdisplayskip}{3pt}
\begin{equation}
\mathcal R_k=\left\langle G_k^{\mathrm{LaP}},c_k^{\mathrm{LaP}},
A_k^{\mathrm{LaP}},b_k^{\mathrm{LaP}}\right\rangle,
\label{eq:Rk_identity_CZ}
\end{equation}
\endgroup
where
\begingroup
\setlength{\abovedisplayskip}{3pt}  
\setlength{\belowdisplayskip}{3pt}
\begin{gather}
{
G_k^{\mathrm{LaP}}\!=\!\tfrac12\widehat L_k,    c_k^{\mathrm{LaP}}\!=\!E_kd_k+\tfrac12H_k\mathbf1_k,A_k^{\mathrm{LaP}}\!=\!\begin{bmatrix}\widehat C_k\\\widehat S_k\end{bmatrix},
\label{eq:identity_closed_matrices}} \\
{
b_k^{\mathrm{LaP}}\!=\!\left[
\begin{bmatrix}-2a_k^{(1)}\\0_{r_k-1}\end{bmatrix}; \cdots; \begin{bmatrix}-2a_k^{(2^k)}\\0_{r_k-1}\end{bmatrix}; 2-2^{k+1}\right],
\label{eq:bk_identity}
}
\end{gather}
\endgroup
with $i \in[2^k]$, $\delta^{(i)}=\sigma^{(i)}-\frac12\mathbf1_k$, 
\begingroup
\setlength{\abovedisplayskip}{3pt}  
\setlength{\belowdisplayskip}{3pt}
\begin{equation*}
\begin{aligned}
& \widehat L_k^{(i)}= [\ E_kT_k+H_k\delta^{(i)}e_{1,r_k}^\top, \ -E_kT_k+H_k\delta^{(i)}e_{1,r_k}^\top\ ],
\\
& \widehat C_k^{(i)}=
\begin{bmatrix}F_k^yT_k+a_k^{(i)}e_{1,r_k}^\top&-F_k^yT_k+a_k^{(i)}e_{1,r_k}^\top\\R_k&R_k\end{bmatrix}, \\
& R_k=[(e_{2,r_k}-e_{1,r_k})^\top;\ldots;(e_{r_k,r_k}-e_{1,r_k})^\top], \\
&\widehat L_k=[\widehat L_k^{(1)}\ \cdots\ \widehat L_k^{(2^k)}], \quad \widehat C_k=\operatorname{blkdiag}_{i=1}^{2^k}\widehat C_k^{(i)}, \\
& \widehat S_k=[e_{1,r_k}^\top\ e_{1,r_k}^\top\ \cdots\ e_{1,r_k}^\top\ e_{1,r_k}^\top].
\end{aligned}
\end{equation*}
\endgroup


\end{theorem}

\begin{remark}
\label{rem:fs-vs-RLT}
For $k \in [n_b]$, Theorem~\ref{thm:identity_factor_one_shot_CZ} yields a CZ representation of $\overline{\mathcal H}_k$ with $m_k^{\mathrm{LaP}}=2^{k+1}(m+n_b-k)$ continuous factors and $q_k^{\mathrm{LaP}}=2^k(q+m+n_b-k-1)+1$ equality constraints. In comparison, the level-$k$ RLT construction in~\cite{glunt2025sharp} yields $m_k^{\mathrm{RLT}}=2^{n_b}(m+1)+2^{k+1}\binom{n_b}{k}m-1$ continuous factors and $q_k^{\mathrm{RLT}}=q\sum_{i=0}^{k}\binom{n_b}{i}+2^{k+1}\binom{n_b}{k}m$ equality constraints. However, the relaxation levels have different meanings: the proposed lift-and-project hierarchy retains $k$ binary factors while relaxing the remaining $n_b-k$ factors, whereas RLT imposes level-$k$ reformulation-linearization constraints  involving the binary factors. Thus, the same value of $k$ does not necessarily yield comparable approximation tightness.


At $k=n_b$, both constructions yield exact representations of $\operatorname{conv}(\mathcal H)$, with $m_{n_b}^{\mathrm{RLT}}-m_{n_b}^{\mathrm{LaP}}
=2^{n_b}(m+1)-1$ and 
$q_{n_b}^{\mathrm{RLT}}-q_{n_b}^{\mathrm{LaP}}
=2^{n_b}(m+1)-1$.  Thus, the proposed lift-and-project construction achieves exactness with fewer continuous factors and equality constraints than the full RLT construction.

\end{remark}

\begin{example} \label{ex:convHZ}
This example illustrates the hierarchy of CZ overapproximations of the convex hull of an HZ $\mathcal H$ constructed using Theorem~\ref{thm:identity_factor_one_shot_CZ}. The HZ has $n_b=6$ binary factors and represents a union of 50 nonempty CZs. For each $k\in[6]$, we construct $\overline{\mathcal H}_k$ by retaining the binary restrictions on the first $k$ factors while relaxing the remaining ones. As shown in Fig.~\ref{fig:cvxHZ_ex}, the overapproximations become progressively tighter as $k$ increases, with the exact convex hull recovered at $k=6$.



\begin{figure}[!bt]
     \centering     \includegraphics[width=0.85\linewidth]{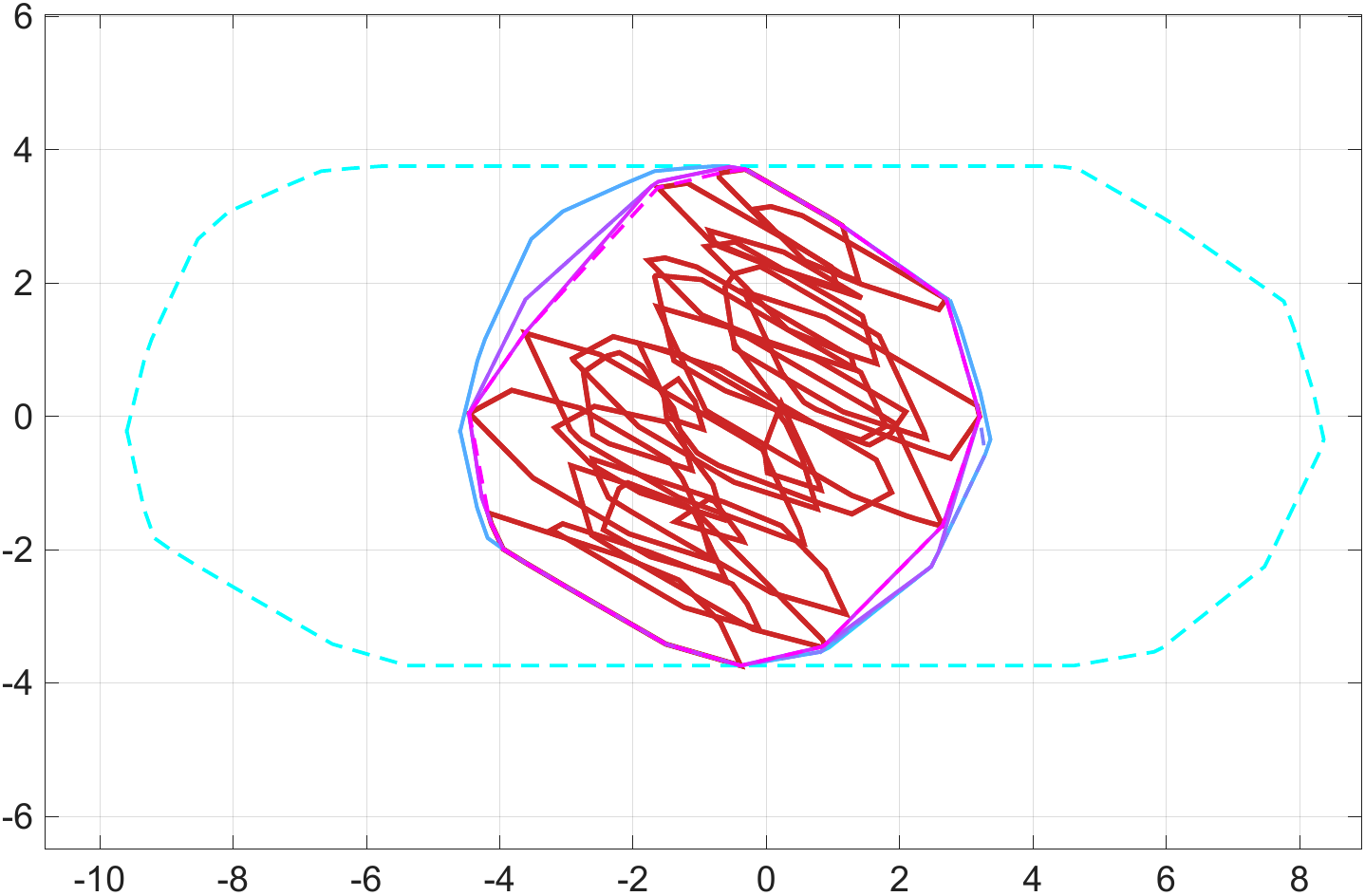}         \includegraphics[width=0.8\linewidth]{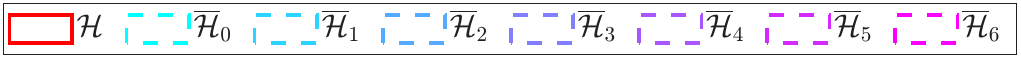}
     \caption{The HZ $\mathcal H$ (red) and its CZ over-approximations $\overline{\mathcal H}_k$,  $k=0,\ldots,6$, constructed using  Theorem~\ref{thm:identity_factor_one_shot_CZ}. The overapproximations become progressively tighter as $k$ increases, with $\overline{\mathcal H}_6=\operatorname{conv}(\mathcal H)$. }
        \label{fig:cvxHZ_ex}
\end{figure}
\end{example}

\section{Forward Invariance Verification of NNCSs} \label{sec:verify_FI}

In this section, we address Problem~\ref{prob1} by combining the results of Sections~\ref{sec:cz-in-cz} and \ref{sec:hz-exact-hull}.


We first construct the exact one-step FRS of the NNCS \eqref{eq:nncs} from a CZ-represented initial set $\mathcal C$. Following~\cite{zhang2023backward}, we exploit the graph set of the FNN $\pi$ over $\mathcal C$, defined as 
\begingroup
\setlength{\abovedisplayskip}{3pt}  
\setlength{\belowdisplayskip}{3pt}
\begin{equation*}
\mathcal{G}_\pi(\mathcal{C}) = \left\{ \mat{x \\ u}\mid  u = \pi(x),x\in\mathcal{C}\right\} \subset \mathbb{R}^{n_x+n_u}.
\end{equation*}
\endgroup
The following lemma establishes an exact HZ representation of this graph set. 

\begin{lemma}[{Adapted from Theorem 1 of \cite{zhang2023backward}}] \label{lem:nngraph}
Given a  ReLU-activated FNN $\pi:\mathbb{R}^{n_x} \rightarrow \mathbb{R}^{n_u}$ and a CZ $\mathcal{C}\subset\mathbb{R}^{n_x}$, the graph set $\mathcal G_\pi(\mathcal C)$ admits an exact HZ representation $\mathcal H_\pi(\mathcal C)=\hz{\pi}$, i.e., $\mathcal H_\pi(\mathcal C)=\mathcal G_\pi(\mathcal C)$.

\end{lemma}

The construction of $\mathcal H_\pi (\mathcal C)$ is provided in \cite[Algorithm~1]{zhang2023backward}. Based on this representation, the following result characterizes the exact one-step FRS of NNCS~\eqref{eq:nncs} as an HZ.

\begin{lemma}
\label{thm:one-step-frs}
Given a CZ $\mathcal C\subseteq\mathbb R^{n_x}$, a ReLU-activated FNN $\pi$, and its graph-set HZ representation $\mathcal H_\pi(\mathcal C)$, the one-step FRS of the NNCS~\eqref{eq:nncs} from $\mathcal C$ admits the exact HZ representation
\begingroup
\setlength{\abovedisplayskip}{3pt}  
\setlength{\belowdisplayskip}{3pt}
\begin{equation}
\label{eq:one-step-frs}
\mathcal R_\pi(\mathcal C)
=
\begin{bmatrix}
A & B
\end{bmatrix}
\mathcal H_\pi(\mathcal C).
\end{equation}
\endgroup
\end{lemma}
\begin{proof}
By definition, 
$\mathcal R_\pi(\mathcal C)=\left\{Ax+B\pi(x)\middle|x\in\mathcal C\right\}$. Since $\mathcal H_\pi(\mathcal C)=\mathcal G_\pi(\mathcal C)$ by Lemma~\ref{lem:nngraph}, we have 
$\begin{bmatrix}A & B\end{bmatrix}
\mathcal H_\pi(\mathcal C)
=\left\{
\begin{bmatrix}A & B\end{bmatrix}
\begin{bmatrix}
x\\u
\end{bmatrix}\middle|x\in\mathcal C,u=\pi(x)\right\} 
=\left\{Ax+Bu\middle|x\in\mathcal C,u=\pi(x)\right\} 
=\left\{Ax+B\pi(x)\middle|x\in\mathcal C
\right\} 
=\mathcal R_\pi(\mathcal C).$
Since HZs are closed under linear maps, $\mathcal R_\pi(\mathcal C)$ is also an HZ.
\end{proof}

\begin{algorithm}[t]
\DontPrintSemicolon
\SetAlgoLined
\KwIn{NNCS matrices $A,B$; controller $\pi$; CZ $\Cset$.}
\KwOut{\textsc{Verified} or \textsc{Falsified}.}

Construct an exact HZ-based NN graph set
$
\Hset_\pi({\Cset});
$ \label{alg:line1}

$\Rset_\pi(\Cset)\leftarrow[A\;B] \cdot \Hset_\pi({\Cset})$;  \tcp*{Lem.~\ref{thm:one-step-frs}} \label{alg:line2}

Get $n_b$ from $\mathcal R_\pi(\mathcal C)$;

\For{$k\leftarrow0$ \KwTo $n_b$}{
    $
    \Zset_k\leftarrow \overline{\mathcal{H}}_k(\Rset_\pi(\Cset));
    $ 
    \tcp*{\eqref{eq:R0} or Thm.~\ref{thm:identity_factor_one_shot_CZ}} \label{alg:line4}

    Reformulate $\Zset_k$ to satisfy Assum.~\ref{assump:affine-hull-condition};
        \tcp*{Remark~\ref{rem:implicit-boundary-elimination}}\label{alg:assumption2}

    \If(\label{alg:containment-test}\tcp*[f]{Thm.~\ref{thm:MILP_exact} or \ref{thm:cz-containment-sufficient}, or Cor.~\ref{cor:reduced-containment}}){$\Zset_k \subseteq \mathcal C$}{
        \Return{\textsc{Verified}}
    }
}
\Return{\textsc{Falsified}}


\caption{Forward-Invariance Verification for the NNCS~\eqref{eq:nncs}}
\label{alg:forward_invariance_verification}
\end{algorithm}

The procedure for solving Problem \ref{prob1} is provided in Algorithm \ref{alg:forward_invariance_verification}.
Line~\ref{alg:line1} constructs an exact HZ representation of the graph of $\pi$ over $\mathcal C$ using Lemma~\ref{lem:nngraph}, and line~\ref{alg:line2} computes the exact one-step FRS $\mathcal R_\pi(\mathcal C)$ using Lemma~\ref{thm:one-step-frs}. 
At each iteration $k$, $\overline{\mathcal H}_k(\mathcal R_\pi(\mathcal C))$ in line~\ref{alg:line4} applies \eqref{eq:R0} when $k=0$ and Theorem~\ref{thm:identity_factor_one_shot_CZ} when $k \geq 1$ to construct a CZ $\mathcal Z_k$ that over-approximates $\operatorname{conv}(\mathcal R_\pi (\mathcal C))$.
By \eqref{eqHk}, these CZs form a nested hierarchy of over-approximations satisfying $\operatorname{conv}\!\bigl(\mathcal R_\pi(\mathcal C)\bigr) =\mathcal Z_{n_b} \subseteq\cdots\subseteq \mathcal Z_0$. 
Line~\ref{alg:assumption2} then checks Assumption~\ref{assump:affine-hull-condition} for ${\mathcal Z}_k$ and, when needed, applies the procedure described in Remark~\ref{rem:implicit-boundary-elimination} to obtain an equivalent representation satisfying this assumption.
Line~\ref{alg:containment-test} checks the containment $\mathcal Z_k \subseteq \mathcal C$ using the LP-based conditions~\eqref{eq:LP_origin} in Theorem~\ref{thm:cz-containment-sufficient}, or Corollary~\ref{cor:reduced-containment} when $\mathcal C$ satisfies \eqref{eq:equality-locking}, provided the applicable assumptions hold. If containment is certified, then $\mathcal R_\pi(\mathcal C)\subseteq\mathcal Z_k\subseteq\mathcal C$, establishing the forward invariance of $\mathcal C$. 
If containment is not certified at any earlier iteration, the algorithm proceeds to $k=n_b$, where $\mathcal Z_{n_b}=\operatorname{conv}(\mathcal R_\pi(\mathcal C))$. Since $\mathcal C$ is convex, $\mathcal Z_{n_b}\subseteq\mathcal C$ is equivalent to the forward invariance of $\mathcal C$. If $\mathcal Z_{n_b}$ satisfies Assumption~\ref{assump:affine-hull-condition} and $\mathcal C$ satisfies \eqref{eq:equality-locking}, Theorem~\ref{thm:cz-containment-exact} provides an exact LP-based containment test, with the reduced formulation~\eqref{eq:LP_reduced} in Corollary~\ref{cor:reduced-containment} also applicable. Otherwise, the exact MILP~\eqref{eq:cz-containment-exact-milp} in Theorem~\ref{thm:MILP_exact} is invoked. Finally, the algorithm returns \textsc{Verified} if containment is certified and \textsc{Falsified} if the exact containment test fails.



\begin{remark}\label{remarkcompare}
The three containment formulations in Section~\ref{sec:cz-in-cz} offer different computational trade-offs when employed in Algorithm~\ref{alg:forward_invariance_verification}.
\begin{itemize}
\item The MILP~\eqref{eq:cz-containment-exact-milp} provides an exact containment test without Assumption~\ref{assump:affine-hull-condition}. As discussed in Remark \ref{remarkmilp}, the number of binary variables in \eqref{eq:cz-containment-exact-milp} depends only on the state dimension $n$ and the CZ representation of $\mathcal C$, and thus remains constant across iterations. When $n$ is small and $\mathcal C$ has a compact CZ representation, the MILP may be computationally competitive despite variations in the number of continuous variables and constraints across iterations.
\item The LP~\eqref{eq:LP_origin} is solvable in polynomial time in the size of its formulation and preserves the sparsity of the CZ representations.
\item When $\mathcal C$ satisfies Assumption~\ref{assump3}, the reduced LP~\eqref{eq:LP_reduced} uses fewer decision variables and constraints than~\eqref{eq:LP_origin}. However, the reduction may yield denser coefficient matrices, potentially offsetting the computational advantages in practice.
\end{itemize}
All three formulations share a scalability limitation. In the construction of Theorem~\ref{thm:identity_factor_one_shot_CZ}, the set representation complexity of $\mathcal Z_k$ can grow exponentially with the number $k$, thus increasing the size of the resulting containment problems. 
CZ order reduction techniques and compact over-approximations of $\mathcal Z_k$ may reduce the problem size at the cost of additional conservatism. Investigating these approaches and quantifying their performance are directions for future work.
\end{remark}

The following theorem establishes the soundness, completeness, and finite termination of Algorithm~\ref{alg:forward_invariance_verification}. The result follows from the soundness of the LP-based containment conditions, the equality $\mathcal Z_{n_b}=\operatorname{conv}(\mathcal R_\pi(\mathcal C))$, the exact LP- or MILP-based containment test at the final iteration, and the finite number of relaxation levels. The proof is omitted for brevity. 

\begin{theorem}
\label{thm:verification-correctness}
Algorithm~\ref{alg:forward_invariance_verification} terminates in at most $n_b+1$ iterations and returns \textsc{Verified} if and only if $\mathcal C$ is forward invariant under the NNCS~\eqref{eq:nncs}; otherwise, it returns \textsc{Falsified}.
\end{theorem}

\begin{example} \label{ex:nncs-forward-invariance}
\begin{table*}[!t]
    \centering
    \footnotesize
    \setlength{\tabcolsep}{6pt}
    \renewcommand{\arraystretch}{1.4}
    \begin{tabular}{|c|cc|c|c|c|cc|c|}
        \hline
        \multirow{2}{*}{$k$}
        & \multicolumn{2}{c|}{${\mathcal Z}_k$}
        & MILP \eqref{eq:cz-containment-exact-milp}
        & LP \eqref{eq:LP_origin}
        & Reduced LP \eqref{eq:LP_reduced}
        & \multicolumn{2}{c|}{NSP \eqref{eq:AH-NSP} + AH-poly LP \eqref{eq:linear-encode-ah}}
        & 
        \multirow{2}{*}{\shortstack{Forward invariance\\certified at $k$?}}
        \\
        \cline{2-8}
        & \# Gen. & \# Con.
        & \textbf{Total}
        & \textbf{Total}
        & \textbf{Total}
        & \textbf{Total} & Breakdown
        & \\
        \hline
        $0$ & 44 & 26
            & 0.021 & 0.017
            & \textbf{0.011}
            & 0.026 & $0.012+0.014$ & \xmark \\
        $1$ & 172 & 137
            & 0.024 & 0.008
            & \textbf{0.007}
            & 0.009 & $0.003+0.006$ & \xmark \\
        $2$ & 336 & 269
            & 0.029 & 0.022
            & \textbf{0.015}
            & 0.034 & $0.004+0.030$ & \xmark \\
        $3$ & 656 & 529
            & 0.046 & \textbf{0.028}
            & 0.031
            & 0.083 & $0.010+0.073$ & \xmark \\
        $4$ & 1280 & 1041
            & 0.097 & 0.061
            & \textbf{0.045}
            & 0.225 & $0.014+0.211$ & \xmark \\
        $5$ & 2496 & 2049
            & 0.178 & 0.117
            & \textbf{0.101}
            & 0.776 & $0.031+0.745$ & \xmark \\
        $6$ & 4864 & 4033
            & 0.324 & 0.425
            & \textbf{0.268}
            & 2.716 & $0.087+2.629$ & \xmark \\
        $7$ & 9472 & 7937
            & \textbf{0.627} & 0.773
            & 0.700
            & 10.855 & $0.623+10.232$ & \xmark \\
        $8$ & 18432 & 15617
            & 4.744 & \textbf{3.247}
            & 4.978
            & 50.734 & $0.761+49.973$ & \cmark \\
        \hline
    \end{tabular}
    \caption{Comparison of computation times (in sec) for the containment test at each iteration of Algorithm~\ref{alg:forward_invariance_verification}, using  MILP~\eqref{eq:cz-containment-exact-milp}, 
    LP \eqref{eq:LP_origin}, reduced LP \eqref{eq:LP_reduced}, and the AH-polytope containment LP \eqref{eq:linear-encode-ah} proposed in \cite{sadraddini2019linear} after the NSP conversion~\eqref{eq:AH-NSP}. A check mark indicates that $\mathcal Z_k\subseteq\mathcal C$, which certifies forward invariance of $\mathcal C$ at iteration $k$.
    The breakdown lists the AH-polytope conversion time (left) and the LP solve time (right).
    The fastest total time in each row is shown in bold.}
    \label{tab:containment-computation}
    \vskip -4mm
\end{table*}

This example evaluates the computational performance of the proposed method for forward invariance verification of NNCS~\eqref{eq:nncs}. All computations are performed in MATLAB R2025a on a desktop equipped with an AMD Ryzen 9 9950X3D CPU and 32 GB of RAM, with optimization problems solved using Gurobi~\cite{gurobi}.

\begin{figure}[!ht]
    \centering    
    \vskip -1mm \includegraphics[width=0.85\linewidth]{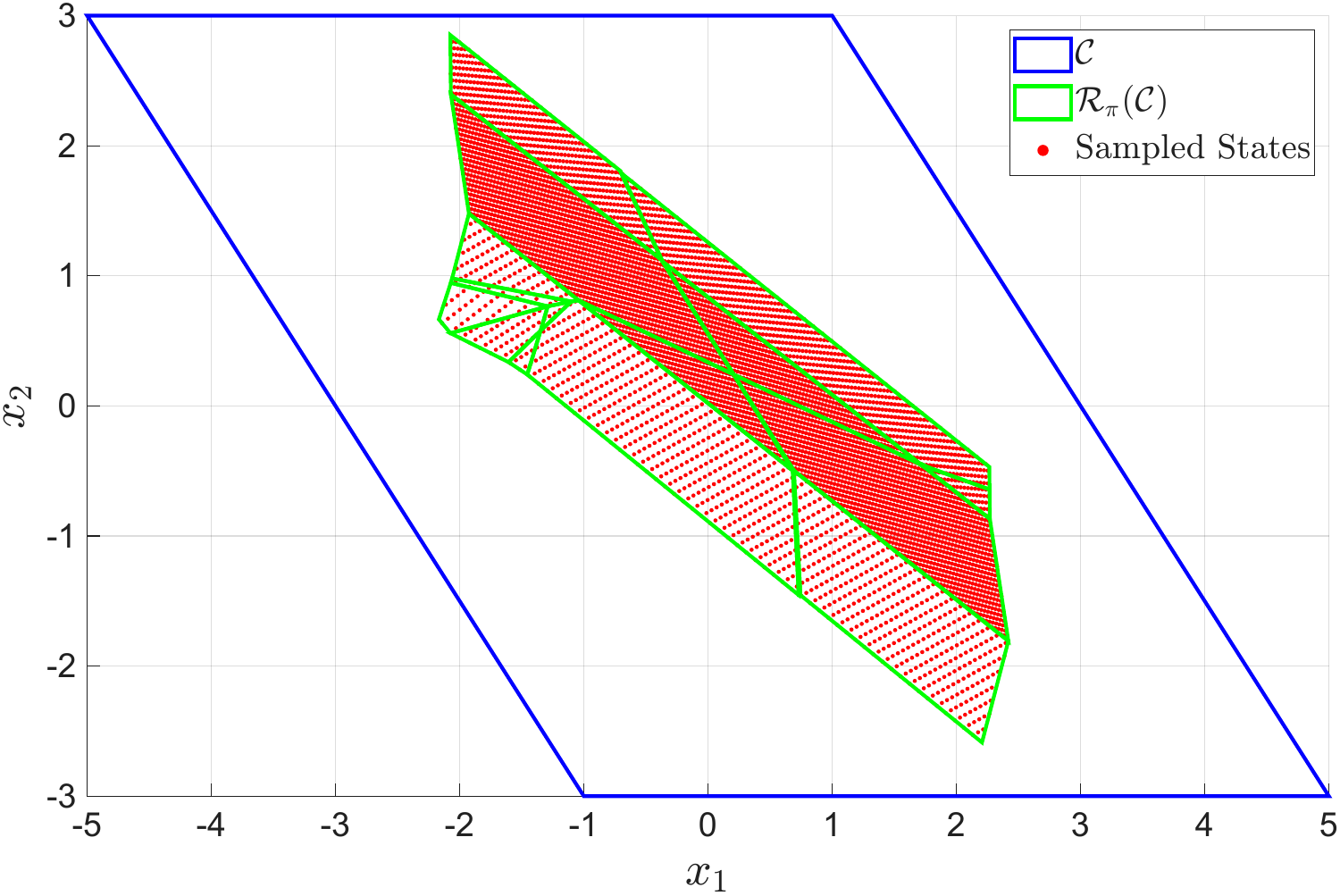}
    \caption{One-step FRS of the double integrator NNCS in Example \ref{ex:nncs-forward-invariance}. The set $\mathcal C$ and the exact one-step FRS $\mathcal R_\pi(\mathcal C)$ are shown in blue and green, respectively. 
    The red dots represent the successor states of 5000 randomly sampled initial states.
    }
    \label{fig:FRS_FI}
\end{figure}
 
Consider the  discrete-time double integrator model in \cite{zhang2023backward}:
\begingroup
\setlength{\abovedisplayskip}{3pt}  
\setlength{\belowdisplayskip}{3pt}
\begin{align*}
{x}(t+1) = \mat{1 & 1 \\ 0 & 1}x(t) + \mat{0.5 \\ 1}{u}(t).  
\end{align*}
\endgroup
The feedback controller $u(t)=\pi(x(t))$ is a three-layer ReLU-activated FNN with two hidden layers of five neurons each, trained on data generated by an MPC controller. We apply Algorithm~\ref{alg:forward_invariance_verification} to verify the forward invariance of the CZ $\mathcal C=\langle\mat{3&-2\\0&3},\mat{0\\0},\emptyset,\emptyset\rangle$. 
Before computing the one-step FRS, we reduce the graph-set HZ $\mathcal H_\pi(\mathcal C)$ by eliminating redundant binary factors using the method in~\cite{zhang2024reachability}.
Since $\mathcal C$ satisfies \eqref{eq:equality-locking}, we verify ${\mathcal Z}_k\subseteq\mathcal C$ using four containment formulations: (i) the MILP~\eqref{eq:cz-containment-exact-milp} in Theorem~\ref{thm:MILP_exact}; (ii) the LP~\eqref{eq:LP_origin} in Theorem~\ref{thm:cz-containment-exact}; (iii) the reduced LP~\eqref{eq:LP_reduced} in Corollary~\ref{cor:reduced-containment}, with $(T^\star,d^\star,N^\star,\Lambda^\star)$ constructed explicitly; and (iv) the AH-polytope containment LP~\eqref{eq:linear-encode-ah} in Lemma~\ref{lem:AH-containment}, applied after converting both ${\mathcal Z}_k$ and $\mathcal C$  into AH-polytopes using NSP. Sparse QR decomposition is employed to accelerate the null-space computations in NSP and the matrix constructions in Corollary~\ref{cor:reduced-containment}.

Fig.~\ref{fig:FRS_FI} illustrates $\mathcal C$, the exact one-step FRS $\mathcal R_\pi(\mathcal C)$, and one-step successor states generated from randomly sampled initial states in $\mathcal C$. The computed FRS is represented by an HZ with 36 continuous factors, 8 binary factors, and 26 equality constraints. The sampled successor states lie within the computed FRS, consistent with its exact construction.

Table~\ref{tab:containment-computation} compares the computational performance of the four containment formulations. 
Despite its higher worst-case computational complexity, the exact  MILP~\eqref{eq:cz-containment-exact-milp} exhibits competitive computational performance in this example and achieves the shortest total computation time at $k=7$; see the discussion in Remark \ref{remarkcompare}. 
The reduced LP~\eqref{eq:LP_reduced} achieves the shortest total computation time at most approximation levels, whereas the LP~\eqref{eq:LP_origin} is faster at $k=3$ and $k=8$. 
At $k=8$, the LP~\eqref{eq:LP_origin} requires $3.247$~s, compared with $4.978$~s for the reduced LP~\eqref{eq:LP_reduced}, despite the latter having fewer decision variables and constraints. 
This difference can be attributed to the loss of sparsity in the matrix constructions. 
While the LP~\eqref{eq:LP_origin} preserves the sparse matrices of the CZ representations, the constructed matrices $T^\star$ and $d^\star$ are considerably denser. 

Moreover, the NSP conversion can reduce sparsity because both the null-space basis $K_x$ and the product $G_xK_x$ in \eqref{eq:AH-NSP} can be denser than the matrices in the original CZ representation.
Consequently, the resulting containment LP~\eqref{eq:linear-encode-ah} becomes substantially more costly as $k$ increases, with additional preprocessing costs from the AH-polytope conversion. At $k=8$, the NSP-based formulation requires $50.734$~s, approximately $15.6$ times that of the LP~\eqref{eq:LP_origin}. Finally, containment ${\mathcal Z}_8\subseteq\mathcal C$ is certified, establishing the forward invariance of $\mathcal C$ by Theorem \ref{thm:verification-correctness}.
\end{example}



\section{Conclusion} \label{sec:concl}
We developed an optimization-based approach for verifying forward invariance of prescribed CZs for discrete-time NNCSs with linear plants and ReLU NN controllers. We derived an exact MILP and sufficient LP conditions for CZ containment directly in the CZ factor spaces, together with conditions for LP exactness and a reduced LP formulation. We also constructed a hierarchy of CZ over-approximations of the convex hull of an HZ, which recovers the exact convex hull at the final level. Combining these results with an exact HZ representation of the one-step FRS yielded a sound, complete, and finitely terminating invariance verification algorithm. Numerical examples demonstrated the effectiveness of the proposed methods. 
Future research will investigate CZ order reduction techniques to balance the tightness and computational cost of convex-hull approximations, quantify the conservatism of the LP-based containment conditions, and develop more efficient relaxations of the exact MILP containment formulation with provable approximation bounds. We will also extend the proposed approach to the computation of invariant sets and the verification of robust controlled invariance.

\appendix



\subsection{Proof of Lemma~\ref{lem:cz-containment-max-min}} \label{app:proof-lem1}
Let $\widehat{\mathcal Y}=\{P_y\xi_y\mid \|\xi_y\|_\infty\le 1\}$.
Since $\widehat{\mathcal Y}$ is a linear image of a nonempty compact box, $\widehat{\mathcal Y}$ is nonempty and compact. For each $\xi_x\in\Xi_x$, the inner minimum $\rho(\xi_x) =\min_{\|\xi_y\|_\infty\le1} \|P_y\xi_y-h(\xi_x)\|_\infty$ in \eqref{eq:cz-containment-max-min} is attained and equals the distance from $h(\xi_x)$ to $\widehat{\mathcal Y}$
in the infinity norm. Since the distance function is $1$-Lipschitz and $h$ is affine, $\rho$ is continuous. Moreover, $\Xi_x$ is nonempty by Assumption~\ref{assump:nonempty} and compact by definition. Thus, the outer maximum in \eqref{eq:cz-containment-max-min} is also attained.

By the compactness of $\widehat{\mathcal Y}$, $\rho(\xi_x)=0$ if and only if $h(\xi_x)\in\widehat{\mathcal Y}$. By the definitions of $P_y$ and $h$, this is equivalent to the existence of $\xi_y\in\Xi_y$ such that $c_x+G_x\xi_x=c_y+G_y\xi_y$.
Since $\rho$ is nonnegative, $V_{\mathrm{bi}}=0$ if and only if this condition holds for every $\xi_x\in\Xi_x$, which is equivalent to $\mathcal X\subseteq\mathcal Y$ by \eqref{eq:iff}.

\subsection{Proof of Theorem~\ref{thm:MILP_exact}}
\label{app:proof-thm1}
For any fixed $\xi_x\in\Xi_x$, the inner minimum $\rho(\xi_x)=\min_{\|\xi_y\|_\infty\le1} \|P_y\xi_y-h(\xi_x)\|_\infty$
in \eqref{eq:cz-containment-max-min} is the optimal value of the
following LP:
\begingroup
\setlength{\abovedisplayskip}{3pt}  
\setlength{\belowdisplayskip}{3pt}
\begin{equation}
\label{eq:cz-milp-inner-lp}
\begin{aligned}
\min_{\xi_y,t}\quad&t\\
\mathrm{s.t.}\quad
&P_y\xi_y-h(\xi_x)\le t\mathbf1,\\
&-P_y\xi_y+h(\xi_x)\le t\mathbf1,\\
&\xi_y\le\mathbf1,\quad-\xi_y\le\mathbf1.
\end{aligned}
\end{equation}
\endgroup
By Lemma~\ref{lem:cz-containment-max-min}, this LP attains its optimal value, and its KKT conditions are necessary and sufficient for optimality. 
Let $\alpha,\beta,\mu,\nu$ be the multipliers associated with the four constraint groups in \eqref{eq:cz-milp-inner-lp}, respectively. With the slacks defined in \eqref{eq:cz-containment-exact-kktstart}--\eqref{eq:cz-containment-exact-slackend}, the KKT conditions consist of stationarity \eqref{eq:cz-containment-exact-dualstart}--\eqref{eq:cz-containment-exact-kktend}, nonnegativity of the slacks and multipliers, and complementarity for the pairs $(\alpha_i,s_i^+)$, $(\beta_i,s_i^-)$, $(\mu_j,a_j^+)$, and $(\nu_j,a_j^-)$.
The binary constraints
\eqref{eq:cz-containment-exact-milp-bigMstart}--\eqref{eq:cz-containment-exact-milp-bigMend}
impose nonnegativity and complementarity for these pairs through the big-M formulation.
Hence, every MILP-feasible solution satisfies
$\xi_x\in\Xi_x$ by \eqref{eq:cz-containment-exact-start} and the KKT
conditions of \eqref{eq:cz-milp-inner-lp}, and therefore has
$t=\rho(\xi_x)$. 

Conversely, consider any optimal solution $(\xi_y,t)$ of~\eqref{eq:cz-milp-inner-lp}, where $t=\rho(\xi_x)$.
By LP strong duality, there exist multipliers satisfying the KKT conditions. We show that the slacks and multipliers satisfy the big-M bounds, which allows us to choose the binary variables and obtain a feasible solution of the MILP~\eqref{eq:cz-containment-exact-milp}. Since $\|\xi_x\|_\infty\le1$, we have $|(h(\xi_x))_i|\le H_i$ for every $i$.  Evaluating the norm in the minimization defining $\rho(\xi_x)$ at the feasible point $\xi_y=0$ gives
\begingroup
\setlength{\abovedisplayskip}{3pt}  
\setlength{\belowdisplayskip}{3pt}
\[
0\le t=\rho(\xi_x)\le \|h(\xi_x)\|_\infty\le D,
\]
\endgroup
Together with $\|\xi_y\|_\infty\le1$, the slack definitions yield
$0\le s_i^\pm\le L_i$ and $0\le a_j^\pm\le2$.
Moreover, $\mathbf1^\top(\alpha+\beta)=1$ gives
$0\le\alpha_i,\beta_i\le1$. Since $a_j^++a_j^-=2$,
complementarity implies that at least one of $\mu_j$ and $\nu_j$
is zero. Stationarity therefore gives
\begingroup
\setlength{\abovedisplayskip}{3pt}  
\setlength{\belowdisplayskip}{3pt}
\[
\mu_j+\nu_j
=|\mu_j-\nu_j|
=\bigl|(P_y^\top(\alpha-\beta))_j\bigr|
\le C_j\mathbf1^\top(\alpha+\beta)
=C_j.
\]
\endgroup
Thus each complementary pair satisfies the bounds in the binary
constraints. For each pair, choose its binary variable to be $1$
if the multiplier is positive and $0$ otherwise. These choices
give a feasible MILP solution with $t=\rho(\xi_x)$.

It follows that the projection of the MILP feasible set onto
$(\xi_x,t)$ is exactly
$\{(\xi_x,\rho(\xi_x))\mid \xi_x\in\Xi_x\}$.
Consequently, the MILP attains its maximum by Lemma~\ref{lem:cz-containment-max-min} and $V_{\mathrm{MILP}}=V_{\mathrm{bi}}$. Lemma~\ref{lem:cz-containment-max-min} gives
$\mathcal X\subseteq\mathcal Y\Leftrightarrow V_{\mathrm{MILP}}=0$.

\subsection{Verification of Assumption~\ref{assump:affine-hull-condition}} 
\label{app:assump2}
We provide two tests for verifying Assumption~\ref{assump:affine-hull-condition}.


{\bf (i) Test 1.} The first test provides a sufficient condition for verifying Assumption~\ref{assump:affine-hull-condition} using a single LP, as established in the following proposition. 

\begin{proposition}
\label{prop:slater-affine-hull}
Consider the following LP:
\begingroup
\setlength{\abovedisplayskip}{3pt}  
\setlength{\belowdisplayskip}{3pt}
\begin{equation}
\begin{aligned}
    \varepsilon^\star:=\max_{\xi,\varepsilon}\quad &\varepsilon\\
    \text{s.t.}\quad &A_x\xi=b_x,\\
    &-\mathbf{1}+\varepsilon\mathbf{1}
      \leq \xi\leq
      \mathbf{1}-\varepsilon\mathbf{1},\\
    &\varepsilon\geq 0.
\end{aligned}
\label{eq:slack-maximization}
\end{equation}
\endgroup
If $\varepsilon^\star>0$, then Assumption \ref{assump:affine-hull-condition} holds.
\end{proposition}

\begin{proof}
If $\varepsilon^\star>0$, there exists $\xi^\star\in\mathcal H_x$ satisfying $\|\xi^\star\|_\infty<1$. Since $\Xi_x\subseteq\mathcal H_x$, we have $\operatorname{aff}(\Xi_x)\subseteq\mathcal H_x$. To prove the reverse inclusion, consider any $v\in\ker(A_x)$. Since $\|\xi^\star\|_\infty<1$, there exists $\bar\alpha>0$ such that $\|\xi^\star+\alpha v\|_\infty\leq 1$ for all $\alpha\in[-\bar\alpha,\bar\alpha]$. Since \(A_x(\xi^\star+\alpha v)=b_x\), the line segment \(\{\xi^\star+\alpha v\mid |\alpha|\leq\bar\alpha\}\) is contained in \(\Xi_x\). Consequently, its affine hull, which contains the entire line \(\xi^\star+\mathbb Rv\), is contained in \(\operatorname{aff}(\Xi_x)\). 
Since $v$ is arbitrary, $\mathcal H_x=\xi^\star+\ker(A_x)\subseteq\operatorname{aff}(\Xi_x)$. Combining the two directions we have  $\operatorname{aff}(\Xi_x)=\mathcal H_x$.
\end{proof}



The converse of Proposition~\ref{prop:slater-affine-hull} does not necessarily hold. For example, let $A_x=e_{k,m_x}^\top$ and $b_x=1$. Then $\Xi_x=\{\xi_x\in[-1,1]^{m_x}\mid(\xi_x)_k=1\}$. Since the remaining coordinates can vary independently in $[-1,1]$, we have $\operatorname{aff}(\Xi_x)=\{\xi_x\in\mathbb R^{m_x}\mid(\xi_x)_k=1\}=\mathcal H_x$, satisfying Assumption~\ref{assump:affine-hull-condition}. However, every $\xi_x\in\Xi_x$ satisfies $(\xi_x)_k=1$, yielding $\varepsilon^\star=0$ in \eqref{eq:slack-maximization}.


{\bf (ii) Test 2.} The second test provides an exact characterization of Assumption~\ref{assump:affine-hull-condition} by using multiple LPs to identify the box constraints that are active throughout $\Xi_x$. For each $i\in[m_x]$, compute the coordinate extrema through the following LPs:
\begingroup
\setlength{\abovedisplayskip}{3pt}  
\setlength{\belowdisplayskip}{3pt}
\begin{equation}
\underline{\xi}_{x,i}:=\min_{\xi\in\Xi_x}e_i^\top\xi,\qquad    \overline{\xi}_{x,i}:=\max_{\xi\in\Xi_x}e_i^\top\xi.
    \label{eq:coordinate-extrema}
\end{equation}
\endgroup
Since $\Xi_x$ is nonempty and compact, both extrema are attained. Define the index sets
\begingroup
\setlength{\abovedisplayskip}{3pt}  
\setlength{\belowdisplayskip}{3pt}
\begin{equation}
\begin{aligned}
    \mathcal I_x^+&:=\left\{i\in [m_x]\;\middle|\;\underline{\xi}_{x,i}=\overline{\xi}_{x,i}=1\right\},\\
    \mathcal I_x^-&:=\left\{i\in[m_x]\;\middle|\;\underline{\xi}_{x,i}=\overline{\xi}_{x,i}=-1\right\}.
\end{aligned}
\label{eq:implicit-index-sets}
\end{equation}
\endgroup
These sets identify the boundary equalities $e_i^\top\xi=1$ and $e_i^\top\xi=-1$ that hold throughout $\Xi_x$, respectively. Define the corresponding affine subspace
\begingroup
\setlength{\abovedisplayskip}{3pt}  
\setlength{\belowdisplayskip}{3pt}
\begin{equation}
\mathcal E_x:=\left\{\xi\in\mathbb R^{m_x}\;\middle|\;e_i^\top\xi=1,\ \forall i\in\mathcal I_x^+,\quad e_i^\top\xi=-1,\ \forall i\in\mathcal I_x^-\right\},
\label{eq:implicit-equality-subspace}
\end{equation}
\endgroup
with $\mathcal E_x=\mathbb R^{m_x}$ when $\mathcal I_x^+=\mathcal I_x^-=\varnothing$. The following proposition establishes the exact test.

\begin{proposition}
\label{prop:affine-hull-test}
Assumption~\ref{assump:affine-hull-condition} holds if and only if
every boundary equality defining $\mathcal{E}_x$ in \eqref{eq:implicit-equality-subspace} is implied by the
explicit equality system $A_x\xi=b_x$. Equivalently,
\begingroup
\setlength{\abovedisplayskip}{3pt}  
\setlength{\belowdisplayskip}{3pt}
\begin{align}
    \forall i\in\mathcal{I}_x^+, \ 
    &
    \exists\lambda_i\in\mathbb R^{q_x}:\quad
    \lambda_i^\top A_x=e_i^\top,
    \quad
    \lambda_i^\top b_x=1,
    \label{eq:implicit-plus}\\
    \forall i\in\mathcal{I}_x^-, \
    &
    \exists\lambda_i\in\mathbb R^{q_x}:\quad
    \lambda_i^\top A_x=e_i^\top,
    \quad
    \lambda_i^\top b_x=-1.
    \label{eq:implicit-minus}
\end{align}
\endgroup
\end{proposition}
\begin{proof}
By \eqref{eq:affine-hull-xi-characterization}, $\operatorname{aff}(\Xi_x)=\mathcal H_x\cap\mathcal E_x$. Thus, Assumption~\ref{assump:affine-hull-condition} holds if and only if $\mathcal H_x\subseteq\mathcal E_x$, i.e., every equality defining $\mathcal E_x$ holds throughout $\mathcal H_x$. 
Consider any such equality $e_i^\top\xi=s$, where $s\in\{-1,1\}$. Suppose it holds for all $\xi\in\mathcal H_x$. Since $\mathcal H_x$ is nonempty, choose $\xi_0\in\mathcal H_x$. For any $v\in\ker(A_x)$, both $\xi_0$ and $\xi_0+v$ belong to $\mathcal H_x$, implying $e_i^\top v=0$. Hence, $e_i\in\ker(A_x)^\perp=\operatorname{range}(A_x^\top)$, so there exists $\lambda_i\in\mathbb R^{q_x}$ satisfying $\lambda_i^\top A_x=e_i^\top$. Moreover, $\lambda_i^\top b_x=\lambda_i^\top A_x\xi_0=e_i^\top\xi_0=s$. Conversely, if such a $\lambda_i$ exists, then every $\xi\in\mathcal H_x$ satisfies $e_i^\top\xi=\lambda_i^\top A_x\xi=\lambda_i^\top b_x=s$. Applying this equivalence to all boundary equalities in $\mathcal E_x$ proves the result.
\end{proof}

\subsection{Proof of Lemma~\ref{lem:affine-identity}} \label{app:proof_lem:affine-identity}

We first prove that
\begingroup
\setlength{\abovedisplayskip}{3pt}  
\setlength{\belowdisplayskip}{3pt}
\begin{equation}
    Fz+g=0, \ \forall z \in \Xi_x \!\iff\! Fz+g=0, \ \forall z \in \operatorname{aff}(\Xi_x). \label{eq:lem3}
\end{equation}
\endgroup
The reverse implication follows from $\Xi_x\subseteq\operatorname{aff}(\Xi_x)$. For
the forward implication, since $\Xi_x$ is not empty by Assumption~\ref{assump:nonempty}, let $z\in\operatorname{aff}(\Xi_x)$. Then there exist $z_1,\ldots,z_r\in \Xi_x$ and scalars $\alpha_1,\ldots,\alpha_r$ satisfying $\sum_{i=1}^{r}\alpha_i=1$ and $z=\sum_{i=1}^{r}\alpha_i z_i$. Consequently,
\begingroup
\setlength{\abovedisplayskip}{3pt}  
\setlength{\belowdisplayskip}{3pt}
\[
    Fz+g
    =\sum_{i=1}^{r}\alpha_iFz_i
      +\left(\sum_{i=1}^{r}\alpha_i\right)g
    =\sum_{i=1}^{r}\alpha_i(Fz_i+g)=0,
\]
\endgroup
which completes the proof of \eqref{eq:lem3}.

By Assumption~\ref{assump:affine-hull-condition} and \eqref{eq:lem3}, it remains to show that $Fz+g=0$ for all $z\in\mathcal H_x$ if and only if there exists a matrix $M$ satisfying $F=MA_x$ and $g=-Mb_x$.


Suppose first that $F=MA_x$ and $g=-Mb_x$. For any $z\in \mathcal{H}_x$, $Fz+g=MA_xz-Mb_x=M(A_xz-b_x)=0$.
Conversely, suppose that $Fz+g=0$ for all $z\in \mathcal{H}_x$. Since $\mathcal{H}_x$ is nonempty, choose $z_0\in \mathcal{H}_x$. For every $v\in\ker(A_x)$, the point $z_0+v$ also belongs to $ \mathcal{H}_x$. Hence $0=F(z_0+v)+g=(Fz_0+g)+Fv=Fv.$
Thus $\ker(A_x)\subseteq\ker(F)$. This is equivalent to $\operatorname{row}(F)\subseteq\operatorname{row}(A_x)$, and therefore there exists $M$ such that $F=MA_x$. Evaluating the identity at $z_0$ gives $0=Fz_0+g=MA_xz_0+g=Mb_x+g$,  
which yields $g=-Mb_x$.

\subsection{Proof of  Lemma~\ref{lem:fixed-affine-reformulation}} \label{app:proof-lem:fixed-affine}
We partition the proof into the equality constraints \eqref{eq:xeq}--\eqref{eq:xiyeq} and the inequality bounds \eqref{eq:normeq}. 
Specifically, under Assumptions \ref{assump:nonempty}--\ref{assump:affine-hull-condition},
 \begingroup
\setlength{\abovedisplayskip}{3pt}  
\setlength{\belowdisplayskip}{3pt}
\begin{align*}
    \forall \xi_x \in \Xi_x\!: 
    \text{\eqref{eq:xeq}--\eqref{eq:xiyeq}}
    &\xLeftrightarrow{\makebox[2.0cm][c]{\text{Lemma~\ref{lem:affine-identity}}}}
    \exists \Lambda,N\!: 
    \text{\eqref{eq:thm1}--\eqref{eq:thm4}}, \\
    \forall \xi_x \in \Xi_x\!: 
    \text{\eqref{eq:normeq}}
    &\xLeftrightarrow{\makebox[2.0cm][c]{\text{Strong duality}}}
    \exists U,V,W\!:
    \text{\eqref{eq:thm5}--\eqref{eq:thm6}}.
\end{align*}
\endgroup

For equality constraints \eqref{eq:xeq} and \eqref{eq:xiyeq}, substituting $\xi_y = T\xi_x + d$ into the equality conditions $A_y\xi_y = b_y$ and $c_x + G_x\xi_x = c_y + G_y\xi_y$, we require $A_y(T\xi_x + d) - b_y = 0$ and $c_x + G_x\xi_x - c_y - G_y(T\xi_x + d) = 0$ to hold for all $\xi_x \in \Xi_x$.

Under Assumptions~\ref{assump:nonempty} and \ref{assump:affine-hull-condition}, applying Lemma \ref{lem:affine-identity} to \eqref{eq:xeq} shows that \eqref{eq:xeq} holds for all $\xi_x \in \Xi_x$ if and only if there exists a matrix $N$ such that $G_x - G_y T = N A_x$ and $c_x - c_y - G_y d = -N b_x$.
Similarly, applying Lemma \ref{lem:affine-identity} to \eqref{eq:xiyeq} shows that \eqref{eq:xiyeq} holds for all $\xi_x \in \Xi_x$ if and only if there exists a matrix $\Lambda$ such that $A_y T = \Lambda A_x, \quad A_y d - b_y = -\Lambda b_x$. 
These identities directly give \eqref{eq:thm1}-\eqref{eq:thm4}.
For the inequality bound constraint \eqref{eq:normeq}, it is equivalent to $-\mathbf{1} \leq T\xi_x + d \leq \mathbf{1}$ for all $\xi_x \in \Xi_x$. We process the upper bound $T\xi_x \leq \mathbf{1} - d$ row by row. For the $i$-th row, this is equivalent to 
\begingroup
\setlength{\abovedisplayskip}{3pt}  
\setlength{\belowdisplayskip}{3pt}
\begin{align} \label{eq:max_le1-d}
    \max_{\xi_x} \ \{T_i \xi_x \mid -\mathbf{1} \leq \xi_x \leq \mathbf{1}, A_x \xi_x = b_x\} \leq 1 - d_i,
\end{align}
\endgroup
where $T_i$ is the $i$-th row of $T$.
We construct the dual problem for this optimization problem. Let $\lambda_i^\pm\in\mathbb R_{\ge0}^{m_x},\nu_i\in\mathbb R^{q_x}$ be the dual variables associated with the constraints $\xi_x \leq \mathbf{1}$, $-\xi_x \leq \mathbf{1}$, and $A_x \xi_x = b_x$, respectively. The dual problem is $\min_{\lambda_i^+, \lambda_i^-, \nu_i} \ \{\mathbf{1}^\top \lambda_i^+ + \mathbf{1}^\top \lambda_i^- + b_x^\top \nu_i \mid \lambda_i^+ - \lambda_i^- + A_x^\top \nu_i = T_i^\top, \lambda_i^+, \lambda_i^- \geq 0\}$.
Since $\Xi_x$ is nonempty and compact, the primal LP attains a finite optimal value, and LP strong duality applies. 
By strong duality, \eqref{eq:max_le1-d} holds if and only if the optimal value of the dual problem is less than or equal to $1-d_i$. Vectorizing dual problems above over all rows $i \in [m_y]$ by defining matrices $\Lambda^+$, $\Lambda^-$, and $W^+$ yields:
\begingroup
\setlength{\abovedisplayskip}{3pt}  
\setlength{\belowdisplayskip}{3pt}
\begin{equation} \label{eq:ubcons}
    \begin{aligned}
        & \Lambda^+ - \Lambda^- + W^+ A_x = T,\\
        &(\Lambda^+ + \Lambda^-)\mathbf{1} + W^+ b_x \leq \mathbf{1} - d.
    \end{aligned}
\end{equation}
\endgroup

Applying the same strong duality to the lower bound $-T\xi_x \leq \mathbf{1} + d$ with dual variable matrices $\Pi^+, \Pi^- \geq 0$ and $W^-$ yields:
\begingroup
\setlength{\abovedisplayskip}{3pt}  
\setlength{\belowdisplayskip}{3pt}
\begin{equation} \label{eq:lbcons}
\begin{aligned}
    &\Pi^+ - \Pi^- + W^- A_x = -T,\\
    & (\Pi^+ + \Pi^-)\mathbf{1} + W^- b_x \leq \mathbf{1} + d.
\end{aligned}
\end{equation}
\endgroup
Let $U = \mat{\Lambda^+ \\ \Pi^+}$, $V = \mat{\Lambda^- \\ \Pi^-}$, and $W = \mat{W^+ \\ W^-}$. Then \eqref{eq:ubcons} and \eqref{eq:lbcons} yield \eqref{eq:thm5}-\eqref{eq:thm6}. 

\subsection{Proof of  Theorem~\ref{thm:cz-containment-exact}} \label{app:proof-thm:cz-exact}
The sufficiency follows directly from
Theorem~\ref{thm:cz-containment-sufficient}. It remains to prove
necessity.

Assume that $\mathcal X\subseteq\mathcal Y$. Then, for every $\xi_x\in\Xi_x$, the corresponding state $x=c_x+G_x\xi_x$ belongs to $\mathcal Y$. Therefore, there exists at least one $\xi_y\in\Xi_y$ such that
\begingroup
\setlength{\abovedisplayskip}{3pt}  
\setlength{\belowdisplayskip}{3pt}
\begin{equation}
    P_y\xi_y
    =
    \begin{bmatrix}
        c_x+G_x\xi_x-c_y\\
        b_y
    \end{bmatrix},
    \label{eq:outer-augmented-system}
\end{equation}
\endgroup
where $P_y  = [G_y; A_y]$.
By \eqref{eq:equality-locking}, $P_y$ has full column rank and hence admits
a left inverse $P_y^\dagger$. Partition $P_y^\dagger = [M_1,M_2]$ such that $M_1\in\mathbb{R}^{m_y\times n}$ and
$M_2\in\mathbb{R}^{m_y\times q_y}$. Left-multiplying
\eqref{eq:outer-augmented-system} by $P_y^\dagger$ then yields $\xi_y
=M_1(c_x+G_x\xi_x-c_y)+M_2b_y =M_1G_x\xi_x+M_1(c_x-c_y)+M_2b_y.$
Define $T^\star:=M_1G_x$ and $d^\star:=M_1(c_x-c_y)+M_2b_y$.
Then the feasible $\xi_y$ associated with every 
$\xi_x\in\Xi_x$ is given by $\xi_y=T^\star\xi_x+d^\star$.
Since $P_y$ has full column rank, for every fixed $\xi_x \in \Xi_x$, the feasible value of $\xi_y$ is unique. 
Also, since $\xi_y=T^\star\xi_x+d^\star$ is the parameter guaranteed by
containment, it satisfies
\begingroup
\setlength{\abovedisplayskip}{3pt}  
\setlength{\belowdisplayskip}{3pt}
\begin{align}
    c_x+G_x\xi_x
    &=
    c_y+G_y(T^\star\xi_x+d^\star),
    \label{eq:necessity-affine-state}\\
    A_y(T^\star\xi_x+d^\star)
    &=
    b_y,
    \label{eq:necessity-affine-equality}\\
    \|T^\star\xi_x+d^\star\|_\infty
    &\leq1,
    \label{eq:necessity-affine-bound}
\end{align}
\endgroup
for all
$\xi_x\in\Xi_x$.
Under Assumption~\ref{assump:affine-hull-condition}, Lemma~\ref{lem:fixed-affine-reformulation} shows that \eqref{eq:necessity-affine-state}--\eqref{eq:necessity-affine-bound} and \eqref{eq:thm1}--\eqref{eq:thm6} are equivalent.
Together with Theorem~\ref{thm:cz-containment-sufficient}, this proves the conclusion.

\subsection{Proof of  Corollary~\ref{cor:reduced-containment}} \label{app:proof-coro1}

For sufficiency, suppose that \eqref{eq:LP_reduced} holds.
Then $T^\star,d^\star,N^\star,\Lambda^\star$ and the corresponding matrices $U,V,W$ satisfy \eqref{eq:LP_origin}. By Lemma~\ref{lem:fixed-affine-reformulation}, for every $\xi_x\in\Xi_x$, the factor vector $\xi_y=T^\star\xi_x+d^\star$ belongs to $\Xi_y$ and satisfies $c_y+G_y\xi_y=c_x+G_x\xi_x$.
Hence $\mathcal X\subseteq\mathcal Y$ by \eqref{eq:iff}.
For necessity, suppose that $\mathcal X\subseteq\mathcal Y$. By \eqref{eq:iff}, for each $\xi_x\in\Xi_x$ there exists $\xi_y\in\Xi_y$ such that $P_y\xi_y=h(\xi_x)$.
It follows from \eqref{eq:equality-locking} that $\ker(P_y)=\ker(G_y)\cap\ker(A_y)=\{0\}$.
Thus $P_y^\dagger P_y=I_{m_y}$, and the corresponding $\xi_y$ is uniquely given by $ \xi_y=P_y^\dagger h(\xi_x) = T^\star\xi_x+d^\star$.
Since $\xi_y\in\Xi_y$ and $c_y+G_y\xi_y=c_x+G_x\xi_x$,
the mapping $T^\star\xi_x+d^\star$ satisfies
\eqref{eq:xeq}--\eqref{eq:normeq} for every $\xi_x\in\Xi_x$.
Lemma~\ref{lem:fixed-affine-reformulation} therefore yields
matrices $N,\Lambda,U,V,W$ satisfying \eqref{eq:LP_origin}
with $(T,d)=(T^\star,d^\star)$. In particular, $U,V,W$ satisfy
\eqref{eq:reduced-containment-1}--\eqref{eq:reduced-containment-2}.

It remains to show that the particular
constructions $N^\star$ and $\Lambda^\star$ satisfy the affine compatibility conditions \eqref{eq:reduced-state-linear}--\eqref{eq:reduced-parameter-constant}.
By \eqref{eq:thm1} and \eqref{eq:thm3}, $N^\star=(G_x-G_yT^\star)A_x^\dagger=NA_xA_x^\dagger$ and $\Lambda^\star=A_yT^\star A_x^\dagger=\Lambda A_xA_x^\dagger$.
By the Moore--Penrose identity $A_xA_x^\dagger A_x=A_x$, left multiplication by $A_xA_x^\dagger$ leaves $A_x$ unchanged.
Since $\Xi_x\neq\emptyset$, choose $\bar{\xi}_x\in\Xi_x$. Then $b_x=A_x\bar{\xi}_x$, and hence $A_xA_x^\dagger b_x= A_xA_x^\dagger A_x\bar{\xi}_x= A_x\bar{\xi}_x= b_x.$
Thus, using $N^\star=NA_xA_x^\dagger$ and $\Lambda^\star=\Lambda A_xA_x^\dagger$, we obtain $ N^\star A_x = NA_x$, $N^\star b_x = Nb_x$, $\Lambda^\star A_x = \Lambda A_x$, and $\Lambda^\star b_x = \Lambda b_x$. Therefore, \eqref{eq:thm1} and \eqref{eq:thm2} give $G_x-G_yT^\star = NA_x = N^\star A_x$ and $c_y+G_yd^\star-c_x = Nb_x = N^\star b_x$.
Similarly, \eqref{eq:thm3} and \eqref{eq:thm4} give $A_yT^\star = \Lambda A_x = \Lambda^\star A_x$ and $b_y-A_yd^\star = \Lambda b_x = \Lambda^\star b_x$.
These are precisely \eqref{eq:reduced-state-linear}--\eqref{eq:reduced-parameter-constant}.
Together with the box feasibility conditions already satisfied by $U,V,W$, they establish \eqref{eq:LP_reduced}.

\subsection{Proof of  Proposition~\ref{prop:ah-equivalent-condition}} \label{app:proof-aheq}
Let $S=\operatorname{range}\!\left((H_y^\top)^\dagger Y^\top\right)$ and $K=\ker(H_y^\top)$.
Because $\operatorname{range}((H_y^\top)^\dagger) =\operatorname{range}(H_y)$ and $\operatorname{range}(H_y)=K^\perp$, one has $S\subseteq K^\perp$, and hence $S\cap K=\{0\}$. Therefore the direct-sum condition \eqref{eq:ah-original-condition} is equivalent to
$S+K=\mathbb{R}^{r_y}$. Taking orthogonal complements yields $S^\perp\cap K^\perp=\{0\}.$
Now $K^\perp=\operatorname{range}(H_y)$, 
and, using $\big((H_y^\top)^\dagger\big)^\top=H_y^\dagger$, $S^\perp
    =\ker\!\left(
       \left((H_y^\top)^\dagger Y^\top\right)^\top
      \right)
    =\ker(YH_y^\dagger)$.
Thus \eqref{eq:ah-original-condition} is equivalent to
\begingroup
\setlength{\abovedisplayskip}{3pt}  
\setlength{\belowdisplayskip}{3pt}
\begin{equation}
    \ker(YH_y^\dagger)\cap\operatorname{range}(H_y)=\{0\}.
    \label{eq:ah-intermediate-condition}
\end{equation}
\endgroup
We next prove that \eqref{eq:ah-intermediate-condition} is equivalent to
\eqref{eq:ah-parameter-condition}. Suppose first that
\eqref{eq:ah-intermediate-condition} holds and take
$z\in\ker(Y)\cap\operatorname{range}(H_y^\top)$. Since
$H_y^\dagger H_y$ is the orthogonal projector onto
$\operatorname{range}(H_y^\top)$,
$H_y^\dagger H_yz=z$. Let $v:=H_yz$. Then
$v\in\operatorname{range}(H_y)$ and $YH_y^\dagger v=YH_y^\dagger H_yz=Yz=0.$ 
By \eqref{eq:ah-intermediate-condition}, $v=0$, so
$z\in\ker(H_y)\cap\operatorname{range}(H_y^\top)=\{0\}$.
Hence \eqref{eq:ah-parameter-condition} holds.

Conversely, suppose \eqref{eq:ah-parameter-condition} holds and take
$v\in\ker(YH_y^\dagger)\cap\operatorname{range}(H_y)$. Set
$z:=H_y^\dagger v$. Then
$z\in\operatorname{range}(H_y^\top)$ and $Yz=0$, so
$z=0$ by \eqref{eq:ah-parameter-condition}. Since
$v\in\operatorname{range}(H_y)$, $v=H_yH_y^\dagger v=H_yz=0.$ 
This proves \eqref{eq:ah-intermediate-condition}. Finally,
$\operatorname{range}(H_y^\top)=\ker(H_y)^\perp$, which gives
\eqref{eq:ah-injectivity-effective-directions}.

\subsection{Proof of  Lemma~\ref{lem:identity_leaf_decomposition}} \label{app:proof-lem-identity-leaf}
We prove $\mathcal S_k = \bigcup_{\sigma\in\Sigma_k}\mathcal Z_{k,\sigma}$.
Take \(z\in\mathcal S_k\) and set
\(\sigma=\beta_{J_k}\in\Sigma_k\) and
\(y=E_k^\top z\). Then
\(z=E_ky+H_k\sigma\). Since \(Fz=\widetilde b\),
$
F_k^y y=\widetilde b-F_k^J\sigma.
$
The box constraints inherited from \(\mathcal R_0\) are equivalent to
\(y=d_k+T_k\alpha\) for some \(\alpha\) satisfying \(\|\alpha\|_\infty\leq1\). Substitution gives $F_k^yT_k\alpha+a_k(\sigma)=0$, and hence \(z\in\mathcal Z_{k,\sigma}\). Conversely, every
\(z\in\mathcal Z_{k,\sigma}\) satisfies
\(Fz=\widetilde b\), the box constraints of \(\mathcal R_0\), and
\(\beta_{J_k}=\sigma\in\{0,1\}^k\). Therefore,
\(z\in\mathcal S_k\). This proves $\mathcal S_k = \bigcup_{\sigma\in\Sigma_k}\mathcal Z_{k,\sigma}$. Since \(\mathcal R_k=\operatorname{conv}(\mathcal S_k)\), it follows that $\mathcal R_k=\conv\left(\bigcup_{\sigma\in\Sigma_k}\mathcal Z_{k,\sigma}\right)$.
\subsection{Proof of  Proposition~\ref{prop:identity_balas_leaf_hull}} \label{app:proof-prop-balas}
We apply Lemma~\ref{lem:bounded_disjunctive_hull} with $N=2^k$ and $\mathcal Z_i=\mathcal Z_{k,\sigma^{(i)}}$.
We first establish the correspondence between the two lifted sets $\mathcal Y_k^{\rm LaP}$ and $\mathcal Y_k^{\rm disj}$ , where $\mathcal Y_k^{\mathrm{disj}}$ denotes the set $\mathcal Y^{\mathrm{disj}}$ in Lemma~\ref{lem:bounded_disjunctive_hull} with $N=2^k$ and $\mathcal Z_i=\mathcal Z_{k,\sigma^{(i)}}$ for $i=1,\ldots,2^k$. Then we verify \eqref{eq:lemma_zero_homogeneous_cones}.

By \eqref{eq:fs-embedding-identities}, $z=E_ky+H_k\sigma^{(i)}$ is equivalent to $E_k^\top z=y$ and $H_k^\top z=\sigma^{(i)}$.
Therefore, $\mathcal Z_{k,\sigma^{(i)}}
=\{z\in\R^{n_f}\mid D_i z\leq h_i\},$ 
where $D_i = [F;-F;H_k^\top;-H_k^\top;E_k^\top;-E_k^\top]$, $h_i = [\widetilde b;-\widetilde b;\sigma^{(i)};-\sigma^{(i)};\overline{y}_k;-\underline{y}_k]$, $\underline y_k=d_k-T_k\mathbf1_{r_k}$, and $\overline y_k=d_k+T_k\mathbf1_{r_k}$.
Also, $w\in\mathcal Z_{k,\sigma^{(i)}}$ if and only if there exists $\alpha\in\R^{r_k}$ satisfying
\begingroup
\setlength{\abovedisplayskip}{3pt}  
\setlength{\belowdisplayskip}{3pt}
\begin{equation}
    \label{eq:identity_leaf_alpha_characterization}
    \begin{aligned}
    \|\alpha\|_\infty&\leq1,\\
    F_k^yT_k\alpha+a_k^{(i)}&=0,\\
    E_k(d_k+T_k\alpha)+H_k\sigma^{(i)}&=w.
    \end{aligned}
\end{equation}
\endgroup

We will show that $\mathcal Y_k^{\mathrm{LaP}}$ is an exact lifting of $\mathcal Y_k^{\mathrm{disj}}$ by introducing $\eta_i$. Specifically, 
\begingroup
\setlength{\abovedisplayskip}{3pt}  
\setlength{\belowdisplayskip}{3pt}
\begin{equation}
\label{eq:Yfs_projection_to_disj}
\operatorname{proj}_{z,\{v_i,\lambda_i\}_{i=1}^{2^k}} (\mathcal Y_k^{\mathrm{LaP}})=\mathcal Y_k^{\mathrm{disj}}.
\end{equation}
\endgroup

First, assume that
    $
        \bigl(\{v_i,\eta_i,\lambda_i\}_{i=1}^{2^k},z\bigr)
        \in\mathcal Y_k^{\mathrm{LaP}}.
    $
If $\lambda_i>0$, set $\alpha_i=\eta_i/\lambda_i$.
Dividing the corresponding constraints in
\eqref{eq:identity_extended_polyhedron} by $\lambda_i$ gives $\|\alpha_i\|_\infty\leq1,
F_k^yT_k\alpha_i+a_k^{(i)}=0,
\frac{v_i}{\lambda_i}
=E_k(d_k+T_k\alpha_i)+H_k\sigma^{(i)}.$
Hence $v_i/\lambda_i\in\mathcal Z_{k,\sigma^{(i)}}$ by \eqref{eq:identity_leaf_alpha_characterization}, and therefore $D_i v_i\leq h_i\lambda_i$.
If $\lambda_i=0$, the constraints of $\mm Y_k^{\mathrm{LaP}}$ directly give $\eta_i=0$ and $v_i=0$. Hence $D_i v_i \leq h_i \lambda_i$ also holds in this case. Since the remaining constraints are shared by the two sets $\mathcal Y_k^{\mathrm{LaP}}$ and $\mathcal Y_k^{\mathrm{disj}}$, one can obtain that $\operatorname{proj}_{z,\{v_i,\lambda_i\}_{i=1}^{2^k}} (\mathcal Y_k^{\mathrm{LaP}}) \subseteq\mathcal Y_k^{\mathrm{disj}}.$

Conversely, take $
        \bigl(\{v_i,\lambda_i\}_{i=1}^{2^k},z\bigr)
        \in\mathcal Y_k^{\mathrm{disj}}
    $.
For $\lambda_i>0$, the inequality $D_i v_i\leq h_i \lambda_i$ gives
$v_i/\lambda_i\in\mathcal Z_{k,\sigma^{(i)}}$.
Hence, there exists $\alpha_i$ satisfying
\eqref{eq:identity_leaf_alpha_characterization}. Set $\eta_i=\lambda_i\alpha_i$.
Multiplying these conditions in \eqref{eq:identity_leaf_alpha_characterization} by $\lambda_i$ yields all the corresponding constraints in \eqref{eq:identity_extended_polyhedron}.
For $\lambda_i=0$, we have $D_i v_i\leq0$, so \eqref{eq:lemma_zero_homogeneous_cones} implies $v_i=0$. Choosing $\eta_i=0$ again satisfies those constraints.
Thus, $\mathcal Y_k^{\mathrm{disj}}
\subseteq
\operatorname{proj}_{z,\{v_i,\lambda_i\}_{i=1}^{2^k}}
(\mathcal Y_k^{\mathrm{LaP}}).$ Combining the two inclusions gives \eqref{eq:Yfs_projection_to_disj}.

It remains to verify
\eqref{eq:lemma_zero_homogeneous_cones}.
Since $D_i r\leq0$ implies
$E_k^\top r=0$ and $H_k^\top r=0$,
\eqref{eq:fs-embedding-identities} gives $r=0$.
Therefore, $\{r\in\R^{n_f}\mid D_i r\leq0\}=\{0\}$ holds
for every $i$, including those whose leaf is empty.
Thus Lemma~\ref{lem:bounded_disjunctive_hull},
together with \eqref{eq:Yfs_projection_to_disj},
yields $\operatorname{proj}_z
\bigl(\mathcal Y_k^{\mathrm{LaP}}\bigr)
 =
\operatorname{proj}_z\left(
\operatorname{proj}_{z,
    \{v_i,\lambda_i\}_{i=1}^{2^k}}
\bigl(\mathcal Y_k^{\mathrm{LaP}}\bigr)
\right)                             =
\operatorname{proj}_z
\bigl(\mathcal Y_k^{\mathrm{disj}}\bigr) 
 =
\operatorname{conv}
\left(
\bigcup_{i=1}^{2^k}
\mathcal Z_{k,\sigma^{(i)}}
\right) = \mathcal R_k.$
\subsection{Proof of  Theorem~\ref{thm:identity_factor_one_shot_CZ}} \label{app:proof-thm4}
By Proposition~\ref{prop:identity_balas_leaf_hull}, it suffices to
express the $z$-projection of \eqref{eq:identity_extended_polyhedron}
in CZ form. For each $i\in[2^k]$, define
\begingroup
\setlength{\abovedisplayskip}{3pt}  
\setlength{\belowdisplayskip}{3pt}
\[
    p_i=\tfrac12(\lambda_i\mathbf1_{r_k}+\eta_i),
    \qquad
    q_i=\tfrac12(\lambda_i\mathbf1_{r_k}-\eta_i),
\]
\endgroup
and stack these vectors as
$\zeta_k=[p_1;q_1;\ldots;p_{2^k};q_{2^k}]$.
The inequalities
    \(-\lambda_i\mathbf1_{r_k}\leq\eta_i
    \leq\lambda_i\mathbf1_{r_k}\) and
    \(\lambda_i\geq0\) in
    \eqref{eq:identity_extended_polyhedron} give $p_i,q_i\geq0$, and
$p_i+q_i=\lambda_i\mathbf1_{r_k}$. 
Since $R_k\mathbf1_{r_k}=0$, we have $R_k(p_i+q_i)=0$.
Moreover, since $\lambda_i\geq0$ and $\sum_{i=1}^{2^k}\lambda_i=1$,
we have $\lambda_i\leq1$ for every $i$, which implies $0\leq\zeta_k\leq\mathbf1$.
Conversely, to recover $(\lambda_i,\eta_i)$ from $(p_i,q_i)$, suppose that $p_i,q_i\geq0$ and $R_k(p_i+q_i)=0$. By the definition of $R_k$, all entries of $p_i+q_i$ are equal.
Choose 
\begingroup
\setlength{\abovedisplayskip}{3pt}  
\setlength{\belowdisplayskip}{3pt}
$$
\lambda_i=e_{1,r_k}^\top(p_i+q_i), \qquad \eta_i=p_i-q_i.
$$
\endgroup
Then $p_i+q_i=\lambda_i\mathbf1_{r_k}$, and nonnegativity of $p_i$ and $q_i$ gives $\lambda_i\geq0$ and $-\lambda_i\mathbf1_{r_k}\leq\eta_i \leq\lambda_i\mathbf1_{r_k}$.
Under this substitution, the equality
$F_k^yT_k\eta_i+a_k^{(i)}\lambda_i=0$ in \eqref{eq:identity_extended_polyhedron} and the condition
$R_k(p_i+q_i)=0$ are exactly the rows of
$\widehat C_k^{(i)}[p_i;q_i]=0$.
The equality $\sum_{i=1}^{2^k}\lambda_i=1$ in \eqref{eq:identity_extended_polyhedron} becomes $\widehat S_k\zeta_k=1$.
Thus, after eliminating the $v_i$ using their defining equations in \eqref{eq:identity_extended_polyhedron},
we have $z=E_kd_k+\tfrac12H_k\mathbf1_k+\widehat L_k\zeta_k$ where $0\leq\zeta_k\leq\mathbf1$, $ \widehat C_k\zeta_k=0$, and $\widehat S_k\zeta_k=1$.


Now set $\zeta_k=\tfrac12(\mathbf1+\gamma_k)$. Since $0 \leq \zeta_k \leq \mathbf1$, $\|\gamma_k\|_\infty\leq1$. By the definitions of $\widehat C_k^{(i)}$ and $\widehat S_k$, we have $\widehat C_k^{(i)}\mathbf1_{2r_k}=[2a_k^{(i)};0_{r_k-1}]$ and $\widehat S_k\mathbf1=2^{k+1}$.
Using these identities, the constraints $\widehat C_k\zeta_k=0$ and $\widehat S_k\zeta_k=1$ together yield $A_k^{\mathrm{LaP}}\gamma_k=b_k^{\mathrm{LaP}}$, with the right-hand side given in \eqref{eq:bk_identity}.
Finally, the assignments enumerate all of $\{0,1\}^k$, so
$\sum_{i=1}^{2^k}\delta^{(i)}=0$ and $\widehat L_k\mathbf1
    =2H_k\sum_{i=1}^{2^k}\delta^{(i)}=0$.
Substituting $\zeta_k=\tfrac12(\mathbf1+\gamma_k)$ into the expression for $z$ and using $\widehat L_k\mathbf1=0$ yields $z=c_k^{\mathrm{LaP}}+G_k^{\mathrm{LaP}}\gamma_k$, which proves \eqref{eq:Rk_identity_CZ}.

\bibliographystyle{IEEEtran}
\bibliography{ref}

%
%
%

\end{document}